\documentclass[11pt]{amsart}
\usepackage{amsfonts}
\usepackage{amssymb}
\usepackage{graphicx}
\usepackage{lipsum} 
\usepackage[title]{appendix}
\usepackage{amsmath}
\usepackage{enumitem}
\usepackage{mathrsfs}
\usepackage{hyperref}
\usepackage{comment}
\usepackage{verbatim} 
\usepackage{cancel}
\usepackage[normalem]{ulem} 
\usepackage[dvipsnames]{xcolor} 
\usepackage{anysize}
\usepackage{float}
\usepackage{fancyhdr}
\usepackage{stackrel}
\usepackage{pst-all,pstricks}
\usepackage{booktabs}
\usepackage{xcolor}
\usepackage[foot]{amsaddr}
\usepackage[T1]{fontenc}
\usepackage[letterpaper]{geometry}
\DeclareGraphicsExtensions{.bmp,.png,.pdf,.jpg}
\makeatletter

\usepackage{psfrag}
\usepackage{amsthm}
\usepackage{wrapfig}

\usepackage{color}\definecolor{Red}{cmyk}{0,1,1,0}

\numberwithin{equation}{section}

\usepackage{tikz, tkz-euclide}
\usetikzlibrary{calc}
\usetikzlibrary{decorations.markings}
\usetikzlibrary{fit,decorations.pathmorphing,calc}

\usepackage{bbm}
\definecolor{darkcyan}{rgb}{0.0, 0.55, 0.55}
\newtheorem{teo}{Theorem}[section]

\newtheorem{Lema}{Lemma}[section]
\newtheorem{prop}{Proposition}[section]
\newtheorem{claim}{Claim}[section]
\newtheorem{remark}{Remark}[section]
\newtheorem{defi}{Definition}[section]

\let\l=\lambda

\newcommand{\w}{w}

\newcommand{\calf}{\mathcal F}
\newcommand{\calg}{\mathcal G}
\newcommand{\calm}{\mathcal M}
\newcommand{\calp}{\mathcal P}
\newcommand{\bn}{\mathbb N}
\newcommand{\ph}{\varphi}
\let\b=\beta
\let\x=\xi
\def\call{\mathcal{L}}
\newcommand{\br}{\mathbb{R}}
\def\Var{\mathop{\textrm{\rm Var}}\nolimits} 
 
\def\exp{\mathop{\textrm{\rm exp}}\nolimits}
\def\uno{\mathbbm{1}}

\title[Existence and uniqueness of equilibrium measures ...]{Existence and uniqueness of equilibrium measures for almost additive sequences on countable Markov shifts}

\author{Jorge Littin Curinao}
\address{Universidad Católica del Norte, Departamento de Matemáticas,  Angamos 0610, Antofagasta-Chile}
\email{jlittin@ucn.cl}

\author{Gerardo Corredor Rincón}
\address{Universidad de Las Américas, Facultad de Ingeniería y Negocios, República 71, Santiago de Chile - Chile}
\email{gcorredor@udla.cl}

\author{Elmer R. Beltrán} 
\address{Universidad Nacional de Trujillo, Departamento de Matemáticas,
OASIS Research Group, Av. Juan Pablo II s/n, Trujillo, Perú.} 
\email{ecalderonb@unitru.edu.pe}

\begin{document}

\begin{abstract}
In this article, we prove the existence and uniqueness of equilibrium measures for almost additive sequences of potentials $\calf:=\{\phi_n\}_{n \geq 1}$, defined  on topologically transitive countable Markov shifts  with finite Gurevich pressure. Our results hold under mild regularity conditions and extend the previous works of Barreira \cite{ba}, Mummert \cite{ana}, and Iommi {and Yayama} \cite{iomi}. As a part of our approach, we introduce the concepts of almost eigenmeasures $\nu$ and almost eigenfunctions $h$, which are connected to the Ruelle operator in this setting. In addition, our analysis provides explicit bounds for $\nu$ and $h$ in terms of the  sequence $\calf$ and its associated Ruelle operator.
\end{abstract}
\maketitle
\section{Introduction}
Consider a metric space $X$ and let $(X,T)$ be a dynamical system. The classical thermodynamic formalism studies existence, uniqueness and properties of $T$-invariant probability measures that maximize the value $h(\mu)+\int\phi d\mu$, where $h(\mu)$ is the metric entropy.  These measures are widely known in the mathematical literature as equilibrium states. Typically $(X, T)$ is a countable Markov shift and $\phi\colon X \to\mathbb{R}$ is a continuous potential. Several properties about these observables have been studied using the so called Ruelle operator and variational principles. In particular, in both, the context of finite Markov shifts and countable Markov shifts the Gurevich pressure, recurrence and transience properties have been presented in order to guarantee existence and uniqueness of equilibrium measures (see for instance \cite{BLL13,Gu,m2,sarig} and the references therein). 

As we  have mentioned above, one of the relevant questions is the existence, uniqueness, and properties of equilibrium measures following a physical-mathematical approach. In previous decades, mathematicians such as  Birkhoff \cite{bir1},  Von Neumann \cite{neu},  Kolmogorov \cite{kolmo}, and Sinai \cite{sinai} made significant contributions to the initial development of this area. Later, in  the 70's, the physicist Ruelle \cite{ruelle1} and the mathematician  Bowen \cite{bowen1} introduced the thermodynamic formalism within ergodic theory for topological Markov shifts with a finite number of states. Later, at the end of the 20th century, the thermodynamic formalism  for countable Markov shifts was developed by  Mauldin and  Urbański \cite{m1,m2} for a certain class of Markov shifts, and generalized by Sarig at the beginning of the 21st century in \cite{s3, SarLect, sarig, s2}.

However, many mathematical problems in dynamics require the  understanding of sequences of potentials rather than a single one. For instance, in rigorous statistical mechanics, a more natural framework is the study of thermodynamic limits through a sequence of potentials defined over a finite volume and then letting it grow to infinity. This leads to the necessity of developing a non-additive thermodynamic formalism. Here, we refer the reader to the simultaneous contributions of Barreira \cite{ba} and Mummert \cite{ana} and the references therein, where general definitions for the topological pressure, entropy, variational principle and uniqueness of Gibbs measures were done. Later Iommi and Yayama \cite{iomi} extended the theory to countable Markov shifts, proving that for an almost-additive sequence satisfying the BIP property, there exists a unique Gibbs measure. Subsequent works related to this field include the proof of existence of zero temperature limits in the BIP case \cite{Iommi2014}, the connection between weak Gibbs measures and asymptotically additive sequences \cite{IommiYayama2017}, large deviations \cite{BomfimVarandas2015} and factor maps \cite{Yayama2016}. A relevant paper is due to Cuneo \cite{Cuneo2020}, who proved that almost-additive and asymptotically additive sequences are equivalent to standard additive potentials.

{
In this article, we prove the existence and uniqueness of equilibrium measures for almost additive sequences of potentials, denoted by  $\calf:=(\phi_n)_{n \geq 1}$, defined on a topologically transitive countable Markov shift $\Sigma$, through the construction of a sequence of Ruelle-type operators (see  Definition \ref{n-Ruelle}), enabling the classification of $\calf$ into recurrent/transient and null/positive-recurrent regimes. Using this context, we establish the existence of almost conformal measures in Theorem \ref{teo-automedida} and almost Ruelle-Perron-Frobenius (almost RPF) measures in Theorem \ref{rpfg} respectively, showing that  an almost RPF measure is finite if and only if the sequence of potentials is positive recurrent.\\
\indent The existence of an unique equilibrium measure  is obtained via Theorem \ref{t2}, establishing both that every equilibrium measure is almost RPF and that at most one such measure exists, combined with Theorem \ref{vta}, where the existence of at least one equilibrium measure is proved using a tightness argument.
}The assumptions on the regularity of the sequence are among the least restrictive known in this general setting.

Our results extend those obtained previously by Barreira \cite{ba} and Mummert \cite{ana} in the finite case and Iommi \cite{iomi} for the  BIP case respectively. The approach used in this work is constructive: we explicitly introduce the recurrence properties for almost additive sequences, leading naturally to the notion of almost eigenmeasures $\nu$ and almost eigenfunctions $h$, which are closely connected to an adapted version of the  Ruelle operator for almost additive sequences. As part of our contribution, we obtain bounds for $\nu$ and $h$ in terms of the sequence  $\calf$ and its corresponding Ruelle operator.

One of the relevant applications of these results is the extension of arguments ensuring the existence of accumulation points for zero-temperature limits. Indeed, the existence of a unique equilibrium measure for the sequence  potentials $(t \phi_n)_{n \geq 1}$,  $t>1$ fixed, in the topologically transitive case does not follow directly from existing results, and constitutes one of the main obstacles in addressing this problem. In fact, in a recent preprint, Cao \cite{cao2025} announces the existence of accumulation points; however, the proof of uniqueness of the equilibrium measure presented in this work is incomplete.

The rest of this article is organized as follows. In Section \ref{Preliminaries} we introduce preliminaries on countable Markov shifts and almost additive sequences. In Section \ref{2.1} we define the Ruelle operator for these sequences, including its main properties and the connection with almost eigenmeasures. In Section \ref{2.3} we establish the existence of almost eigenfunctions and eigenmeasures. In Section \ref{c3} we prove the existence of almost Ruelle-Perron-Frobenius  (RPF) measures and establish the connection with equilibrium measures. In Section \ref{uniqueness} we show the existence of a unique equilibrium measure under our main assumptions. {Finally, in Section, \ref{examples} we analyze in detail a class of positive recurrent almost additive sequences with emphasis on the class $\mathcal{R}$ of renewal shifts, introduced previously by Iommi \cite{iommi2007ergodic}, which constitutes a natural example to put in context our main results.}

\section{Preliminaries on Topological Markov Shifts}\label{Preliminaries}

In this section we introduce the basic notions of symbolic dynamics over a countable alphabet. Let $S$ be a countable set of symbols, and let
\(A = (A(i,j))_{S\times S}\) be a \emph{transition matrix}, that is, a matrix with entries in $\{0,1\}$ indicating the  allowed transition between symbols, with the restriction that the matrix has no zero rows or zero columns. We also fix the index set $\mathbb{N}_0 := \mathbb{N} \cup \{0\}$. The \emph{countable Markov shift} is the discrete dynamical system $(\Sigma_A, \sigma)$, where $\Sigma_A$ denotes the set of all \emph{admissible sequences} allowed by the matrix $A$, namely
\[
\Sigma_A :=
\left\{
x = (x_0 x_1 x_2 \ldots) \in S^{\mathbb{N}_0} :
A(x_i, x_{i+1}) = 1 \text{ for all } i \ge 0
\right\}
\]
and the dynamics is given by the (left) \emph{shift map} $\sigma : \Sigma_A \to \Sigma_A$ defined by
\[
\sigma(x_0 x_1 x_2 \ldots) = x_1 x_2 x_3 \ldots .
\]
Since the underlying transition matrix will be clear from the context, we will simply write $\Sigma := \Sigma_A$.  Whenever the alphabet is infinite, we assume without loss of generality $S=\mathbb{N}$. Given $n \geq 1$ and $x_0 x_1 \ldots x_{n-1} \in S^{n}$ fixed, we define the \emph{cylinder set} $[x_0 x_1 \ldots x_{n-1}]$ as
\[
[x_0 x_1 \ldots x_{n-1}]
:= 
\{\, y \in \Sigma : y_i = x_i,\ 0 \leq i \leq n-1 \,\}.
\]
If $[x_0 x_1 \ldots x_{n-1}] \neq \emptyset$ we say that $x_0 x_1 \ldots x_{n-1}$ is an \emph{admissible word} of length $n$. The space $\Sigma$ is endowed with the topology generated by the collection of all cylinder sets. This topology, which is non-compact if $S$ is infinite,  is metrizable with the metric $d : \Sigma \times \Sigma \to \mathbb{R}$ given by
\[
d(x,y) :=
\begin{cases}
1 & \text{if } x_0 \neq y_0,\\
2^{-k} & \text{if } x_i = y_i \text{ for } i \in \{0,\ldots,k-1\}
          \text{ and } x_k \neq y_k,\\
0 & \text{if } x = y.
\end{cases}
\]
It is customary to impose certain \emph{structural assumptions} ensuring an adequate degree of \emph{dynamic connectivity} on the (countable) Markov shift. More precisely,  we will assume that $\Sigma$ is \emph{topologically transitive}; that is, for every pair of symbols $a,b \in S$ there exists an admissible path connecting $a$ to $b$. Stronger forms of dynamic connectivity include \emph{topological mixing}, meaning that there exists  $N \in \mathbb{N}$ such that, for every $n \geq N$, there is an admissible path of length $n$ from $a$ to $b$, 
and the \emph{big images and preimages property (BIP)}, which requires the existence of a finite set of 
symbols $b_1,\ldots,b_N \in S$ such that, for every $a \in S$, there exist indices $1 \leq i,j \leq N$ satisfying $A(a,b_i) = A(b_j,a) = 1 .$

Throughout this work, we will  denote by $\mathcal{B}$ the smallest $\sigma$-algebra containing all the cylinder sets, that is, the Borel $\sigma$-algebra. The collection  of the $\sigma$-finite Borel measures on 
$(\Sigma,\mathcal{B})$ and probability measures will be denoted by $\mathcal{M}(\Sigma)$ and  $\mathcal{M}^1(\Sigma)$ respectively.
We write $\mathcal{M}^{1}_\sigma(\Sigma)$ for the set of all $\sigma$-invariant Borel probability 
measures, that is,
\[
\mathcal{M}_\sigma^{1}(\Sigma)
:= \{\, \mu \in \mathcal{M}^1(\Sigma) : \mu(\sigma^{-1}(A)) = \mu(A) 
\text{ for all } A \in \mathcal{B} \,\}.
\]
Whenever is required, we regard $\mathcal{M}^1(\Sigma)$ as a topological space endowed with the 
weak-$*$ topology. In this topology, a sequence $(\mu_n)_{n \geq 1}\subset\calm^1(\Sigma)$ converges to a measure $\mu\in\calm^1(\Sigma)$ if and only if
\[
\int f \, d\mu_n \;\longrightarrow\; \int f \, d\mu
\quad\text{for every bounded continuous function } f : \Sigma \to \mathbb{R}.
\]
Continuous functions $\phi \colon \Sigma \to \mathbb{R}$ defined on the countable Markov shift are called \emph{potentials}. 
For every $n \geq 1$,  we define the \emph{$n$-th Birkhoff sum} of $\phi$ as 
\(
S_n\phi(x) := \sum_{i=0}^{n-1} \phi \circ \sigma^i(x),
\)
and the \emph{$n$-th variation} of $\phi$ as
\begin{equation*}
  \Var_n(\phi) := 
  \sup\{\, |\phi(x)-\phi(y)| : x,y \in \Sigma,\ x_i = y_i,\ 0 \le i \le n-1 \,\}.
\end{equation*}

We say that $\phi$ has {\it bounded variations} if 
$\sum_{n= 1}^{\infty}\Var_n(\phi)<\infty$.
 On the other hand, we say that $\phi$ is a {\it summable potential} if it satisfies
\begin{equation*}
\sum_{a\in S}\exp\left(\sup\left(\phi|_{[a]}\right)\right)<\infty,
\end{equation*}
where $\sup\left(\phi|_{[a]}\right):=\sup\{\phi(x)\colon x\in[a]\}$. The so called summability condition becomes important here, because it guarantees the finiteness of the Gurevich pressure, and an uniform control on the tails of the equilibrium measures 
(see \cite{BF,jen} for further details).

\subsection{Almost Additive Potentials}
A sequence of potentials $ \mathcal{F} = (\phi_n)_{n \geq 1} $ is said almost additive if there exists a constant $ C \geq 0 $ such that for every $ n, m \in \mathbb{N}$,  $ x \in \Sigma $, the next inequality holds
$$
\lvert \phi_{n+m}(x)-  \phi_{n}(x)-\phi_{m}\circ\sigma^n(x) \rvert \leq C.$$
In particular, if $C=0$ the sequence is  \textit{additive}.  We  say that a sequence  $\calf$  of potentials  \textit{is Bowen}  (see Definition 2.3 from G. Iommi \& Y. Yayama  \cite{iomi}) if 
    $$\overline{V}:=\sup_{n\geq 1} \Var_n(\phi_n)<\infty.$$

For a fixed potential $\phi$, the sequence $(S_n\phi)_{n \geq 1}$  is \textit{Bowen} if  $\sup_{n\geq1}\Var_n(S_n\phi)<\infty$, which coincides with the definition of Bowen class for a fixed potential \cite{bow}. This is an important property, since the thermodynamic formalism is well defined for continuous potentials belonging to the Bowen class \cite{wal}. 

The following definition of recurrence modes for a sequence of potentials generalizes the previous one introduced by O.~Sarig in \cite{sarig} for a single potential, which itself extends the classical concepts of $R$-positivity and $R$-recurrence for non-negative matrices due to D.~Vere-Jones \cite{seneta, vere1, vere2}. For a fixed potential, the classification accordingly to its recurrence mode characterizes the existence of conformal measures and/or equilibrium measures, as established by the 
Ruelle-Perron-Frobenius Theorem  \cite{SarLect, sarig}.

\begin{defi}
Let $\Sigma$ be a countable Markov shift, let $\calf=(\phi_n)_{n \geq 1}$ be an {\bf almost additive sequence} on $\Sigma$ and let $\lambda>0$. Given $a \in S$ fixed, we set 

$$
Z_n(\calf, a):=\sum_{\sigma^n x=x} e^{\phi_n(x)} \mathbbm{1}_{[a]}(x), \quad \quad  Z_n^*(\calf, a):=\sum_{\sigma^n x=x} e^{\phi_n(x)} \mathbbm{1}_{\left\{\varphi_a=n\right\}}(x),
$$
 with $\varphi_a(x):=\mathbbm{1}_{[a]}(x) \inf \left\{n \geq 1: x_n=a\right\}$. The sequence  $\calf$ is said
\begin{enumerate}
    \item {$\lambda$-recurrent}, if $\sum_{n \geq 1} \lambda^{-n} Z_n(\mathcal{F}, a) = \infty$; otherwise, we say that it is {$\lambda$-transient};
    \item {$\lambda$-positively recurrent}, if it is $\lambda$-recurrent and $\sum_{n \geq 1} n \lambda^{-n} Z_n^*(\mathcal{F}, a) < \infty$;
    \item {$\lambda$-null recurrent}, if it is $\lambda$-recurrent and $\sum_{n \geq 1} n \lambda^{-n} Z_n^*(\mathcal{F}, a) = \infty$.
\end{enumerate}
Whenever the value of  $\lambda$ is clear from the context, we omit it from the notation for simplicity.
   \end{defi}
If the countable Markov shift is transitive, the recurrence modes do not depend on the symbol $a \in S$. We provide below some preliminary results related to almost additive sequences.
{
\begin{prop}\label{t3}
Let $\mu\in\mathcal{M}_\sigma^1(\Sigma)$, and let $\calf=(\phi_n)_{n \geq 1}$ be an almost additive sequence with constant $C>0$  such that $\phi_1\in L^1(\mu)$. Then, there exists a  $\sigma$-invariant function $\phi \in L^1(\mu)$,   such that
  $  \lim _{n \rightarrow \infty} \frac{\phi_n}{n}=\phi
$ in $L^1(\mu)$
and  
\begin{equation}\label{AAlimit}
-C \leq \int S_n \phi d \mu -\int {\phi_n}d\mu\leq C, \quad \quad n \geq 1.
\end{equation}
\end{prop}
\begin{proof}
We will prove first the existence of the limit. Note that the sequence $(\phi_n)_{n \geq 1}$ belongs to $L^1(\mu)$. Indeed, from the almost additive property and the fact that $\mu \in \mathcal{M}_{\sigma}^{1}(\Sigma)$ we get
\begin{equation*}
    \int \frac{|\phi_n|}{n} d\mu \leq \frac{1}{n}\int \left(S_n \lvert \phi_1 \rvert+nC\right) d\mu =  \int \left(\lvert \phi_1 \rvert+C\right) d\mu<\infty.
\end{equation*}
Note also that $ (\psi_n)_{n \geq 1}:=(\phi_n + C)_{n \geq 1}$ is sub-additive. In fact $\phi_{n+m} \leq  \phi_{n}+\phi_{m}\circ\sigma^n+C $, and henceforth
$
\phi_{n+m}+C 
\leq  \phi_n+\phi_m\circ \sigma^n+2C
= (\phi_n+C)+(\phi_m\circ \sigma^n+C).
$
As a direct consequence of  Kingman's sub-additive ergodic theorem, there exist $\psi \in L^1(\mu)$ such that $\lim_{n \to \infty}\frac{\psi_n}{n}=\psi$ and
\begin{equation}\label{35.1}
\int \psi d \mu=\inf_{n\geq 1}\int \frac{\psi_n}{n} d\mu .
\end{equation}
Following the same idea, it can be shown that $(\varphi_n)_{n \geq 1}:=(\phi_{n}-C)_{n \geq 1}$ is supper additive.
Consequently, there exists a $\sigma$-invariant function $\varphi \in L^1(\mu)$ such that $\lim_{n \to \infty}\frac{\varphi_n}{n}=\varphi$ and
\begin{equation}\label{35.2}
\int \varphi d \mu= \sup_{n\geq 1}\int \frac{\varphi_n}{n} d \mu .
\end{equation}
Since $\lim_{n\to\infty} \frac{C}{n} = 0$, both sequences of functions converge to the same limit, namely  $\phi \in L^1(\mu)$. Furthermore, from the identity
$
\int \phi \, d\mu = \frac{1}{n}\int S_n \phi \, d\mu,
$
and equations \eqref{35.1}, \eqref{35.2} it follows directly  that
\begin{equation}\label{AuxAA}
   \int  \frac{\phi_n-C}{n} d\mu\leq \frac{1}{n}\int S_n \phi d \mu \leq \int \frac{\phi_n+C}{n}d\mu, 
\end{equation}
which is equivalent to  \eqref{AAlimit}, concluding the proof.
\end{proof}
}

 {
Iommi and Yayama \cite{iomi} introduced the Gurevich pressure for
almost additive sequences on topologically mixing countable Markov
shifts, extending the corresponding notion for a single potential
studied by Sarig \cite{sarig}. 
\begin{defi}
Let $\Sigma$ topologically mixing and let $\calf=(\phi_n)_{n \geq 1}$ be an almost additive sequence on $\Sigma$ with the Bowen property. The {\bf Gurevich pressure} of $\calf$ is defined as
\begin{equation}\label{GPress}
P_G(\calf):=\lim_{n\rightarrow\infty}\frac{1}{n}\log Z_n(\calf,a).
\end{equation}
\end{defi}
 We point out that in the mixing setting, the existence of the limit in \eqref{GPress} is guaranteed and it is independent of the choice $a \in S$. 
}

\subsection{Variational Principle and equilibrium measures}

 Let us define the {\it entropy  of the partition} $\calp$ as
\begin{align*}
    H_\mu(\calp) = - \sum_{A \in \calp} \mu(A) \log \mu(A),
\end{align*}
with the convention $0 \log 0 = 0$. Let us also  define 
\begin{equation*}
\calp^n := \calp \lor \sigma^{-1} \calp \lor \ldots \lor \sigma^{-(n-1)} \calp, \quad \textrm{ where} \quad \ \calp \lor \calp^\prime := \{A \cap A^\prime \mid A \in \calp,  A^\prime \in \calp^\prime\},
\end{equation*}
and $\sigma^{-n} \calp := \{\sigma^{-n}(A), A \in \calp\}$.
The entropy of  $\sigma$ with respect to the partition $\calp$ is  
$$
h_\mu(\sigma, \calp) := \lim_{n \to \infty} \frac{1}{n} H_\mu(\calp^n).
$$
Since $(H_\mu(\calp^n))_{n \geq 1}$ is a  sub-additive sequence, the existence of the limit is guaranteed by Fekete's Lemma  \cite{feke}. In fact
\begin{align}\label{85}
    \lim_{n \to \infty} \frac{1}{n} H_\mu(\calp^n) = \inf_{n\geq 1}\frac{1}{n} H_\mu(\calp^n).
\end{align}
The {\it Kolmogorov-Sinai entropy} (also called {\it metric entropy}) of $\mu$ with respect to $\sigma$ is defined as
\[
h_\mu(\sigma) := \sup \{ ~ h_\mu(\sigma, \calp) ~ : ~ \calp \text{ is a numerable partition such that } H_\mu(\calp) < \infty\}.
\]
Since the dynamic is well understood in our case, from now on we will use the notation $h(\mu):=h_\mu(\sigma)$. 

The following identity is known as {\it the variational principle}.
In the non-additive setting, several versions of this principle
have been obtained by Falconer \cite{f1}, Barreira \cite{ba}, and
Mummert \cite{ana}, under different assumptions. In particular,
Iommi and Yayama \cite[Theorem~3.1]{iomi} established the variational
principle for Bowen almost additive sequences on topologically mixing
countable Markov shifts. More precisely, if
$\mathcal F=(\phi_n)_{n\geq1}$ is a Bowen almost additive sequence
satisfying $\sup\phi_1<\infty$, then
\begin{eqnarray}
P_G(\mathcal F)
&=&
\sup\left\{
h(\mu)
+
\lim_{n\to\infty}\frac{1}{n}\int \phi_n\,d\mu :
\mu\in\mathcal M_\sigma^1(\Sigma)
\text{ and }
\lim_{n\to\infty}\frac{1}{n}\int \phi_n\,d\mu\neq-\infty
\right\}
\nonumber\\
&=&
\sup\left\{
h(\mu)
+
\int\lim_{n\to\infty}\frac{\phi_n}{n}\,d\mu :
\mu\in\mathcal M_\sigma^1(\Sigma)
\text{ and }
\int\lim_{n\to\infty}\frac{\phi_n}{n}\,d\mu\neq-\infty
\right\}.
\label{pv}
\end{eqnarray}
Here, $\mathcal M_\sigma^1(\Sigma)$ denotes the set of
$\sigma$-invariant probability measures on $\Sigma$.

\begin{defi}\label{d3}
Let $\Sigma$ be a {topological mixing countable} Markov shift and let  $\calf=(\phi_n)_{n \geq 1}$ be an almost additive sequence on $\Sigma$. We say that $\mu \in \mathcal{M}_\sigma^1 (\Sigma)$ is  an {\bf equilibrium measure} of $\calf$ if $\lim_{n \to \infty} \int\frac{\phi_n}{n}  \, d\mu \neq -\infty$ and
\begin{align*}
P_G(\mathcal{F})= h(\mu) + \lim_{n \to \infty} &\frac{1}{n} \int \phi_n \, d\mu.
\end{align*}

\end{defi}
{
\begin{remark}\label{mixingenough}
Without loss of generality, we can restrict ourselves to the topologically mixing case. In fact, Lemma 2.2 of Buzzi and  Sarig \cite{buzi}, guarantees that if the existence of equilibrium measures is valid for a topologically mixing Markov shift, then it applies for the topologically transitive case. Indeed, if $p$ denotes the period of
$(\Sigma,\sigma)$, then $\Sigma$ can be decomposed into disjoint pairwise closed sets $\Sigma_0, \ldots, \Sigma_{p-1}$ such that  $\Sigma = \bigcup_{i=0}^{p-1} \Sigma_i$, and $\sigma(\Sigma_i) = \Sigma_{(i+1) \bmod p}$, where every $(\Sigma_i, \sigma^p)$ is topologically mixing. Even so, in the subsequent sections, our definitions and results are kept as general as possible, and the restriction to the topologically mixing setting is used only where strictly required or where it substantially simplifies the computations.
\end{remark}
}

\section{The Ruelle operator and Conformal measures on almost additive sequences}\label{2.1}

In this section, we introduce some technical definitions and preparatory results related to the Ruelle operator and conformal measures for almost additive sequences. Let \( (X, \mathcal{A}, \mu) \) be a $\sigma$-finite measurable space, and let \( T: X \to X \) be a measurable transformation.  
We say that the measure \( \mu \) (or equivalently, the transformation \( T \)) is \emph{non-singular} if the \emph{pushforward} of \( \mu \) by \( T \), namely the measure defined by  
\[
(\mu \circ T^{-1})(E) := \mu(T^{-1}(E)),
\]  
is \emph{equivalent} to \( \mu \); that is,  
\[
\mu(T^{-1}(E)) = 0 \quad \text{if and only if} \quad \mu(E) = 0, \quad \text{for all } E \in \mathcal{A}.
\]
In a Markov shift space \( (\Sigma, \mathcal{B}) \) endowed with a measure \( \mu: \mathcal{B} \to [0, \infty] \),   we define the set function \( \mu \circledcirc \sigma^n \)  by
\begin{equation}\label{dobleball}
\mu \circledcirc \sigma^n(E) := \sum_{\underline{w} \in S^n} \mu\left( \sigma^n(E \cap [\underline{w}]) \right), \qquad \forall~E \in \mathcal{B}, n \geq 1.
\end{equation}
Note that \( \mu \circledcirc \sigma^n \) does not denote a composition or a pushforward; rather, it counts with multiplicity the $n$-preimages coming from each cylinder $[\underline{w}]$ of length $n$. Thus, different points of $E$ lying in distinct cylinders may be mapped by $\sigma^{n}$ to the same image point, which produces multiple contributions for that point. Definition (\ref{dobleball}) is well posed: for each \( \underline{w} \in S^n \), the restriction of \( \sigma^n \) to the cylinder \( [\underline{w}] \) is a homeomorphism onto its image, which ensures that \( \sigma^n(E \cap [\underline{w}]) \in \mathcal{B} \), whenever \( E \in \mathcal{B} \). Moreover, the construction $E\mapsto \mu\circledcirc\sigma^n(E)$ defines a measure, possibly infinite.

Following standard arguments from integration theory, identity \eqref{dobleball} extends to every non-negative measurable function, and hence to every integrable function. Thus,
\begin{equation}\label{92}
        \int f \, d(\mu \circledcirc \sigma^n) \;=\; \sum_{\underline{w} \in S^n}\int_{\sigma^n[\underline{w}]} f(\underline{w}x) \, d\mu(x)
\end{equation}
for every $n \geq 1$ and $f : \Sigma \rightarrow\mathbb{R}$ measurable. We also note that, if  \( \mu \) is non-singular, then \( \mu \ll \mu \circledcirc \sigma^n \). Since the proof follows by applying the same steps as in Lemma~16 of \cite{elm},  it will be omitted here. 
\begin{remark}
From now on, we shall use the notation 
$A = B \pm C$ to mean that $B - C \leq A \leq B + C$, 
and $A = B^{\pm C}$ to mean that $B^{-C} \leq A \leq B^{C}$, respectively.
\end{remark}

\begin{defi}\label{d1}
   Let $\Sigma$ be a countable Markov shift and let $\mathcal{F}=(\phi_n)_{n \geq 1}$ be an almost additive sequence on $\Sigma$. A non-singular measure  $\mu\in\mathcal{M}(\Sigma)$ is called {\bf{almost-$(\mathcal{F},\lambda)$-conformal}}, if it is finite over cylinders and there exists  $\lambda>0$ such that for every $n \geq 1$ the next identity holds
   	\begin{equation}\label{def-conformal}
   	\frac{d\mu}{d(\mu\circledcirc  \sigma^n)}=e^{\pm C}\lambda^{-n}e^{\phi_n}, \ \ \ \mu\text{-a.e.}
   	\end{equation}
   \end{defi}


\subsection{Ruelle operator for almost additive sequences}\label{2.2}

In the classical thermodynamic formalism, that is, when considering a fixed potential \( \phi:\Sigma\to\mathbb{R} \),  the Ruelle operator is defined as
\[
\mathcal{L}_{\phi}f(x)=\sum_{\sigma y = x} e^{\phi(y)} f(y).
\]
Based on the above definition, we now introduce an analogous notion for almost additive sequences.

\begin{defi}\label{n-Ruelle}
Let $\Sigma$ be a countable Markov shift and let \(\mathcal{F} = (\phi_n)_{n \geq 1}\) be a sequence of potentials on \(\Sigma\). For every $n \geq 1$, the {\bf $n$-th Ruelle operator} is defined as
\begin{equation}\label{ru}
\call_{\calf}^{(n)}f(x) := \sum_{\sigma^n y = x} e^{\phi_n(y)} f(y).
\end{equation}
\end{defi}
The identity $\call_\phi^n =\call_\calf^{(n)}$ is fulfilled for the additive sequence $\displaystyle{\calf=(S_n\phi)_{n \geq 1}}$, where $\phi:\Sigma\to\br$ is a fixed potential. On the other hand, if $S$ is a finite alphabet, the  $n$-Ruelle operator is well defined in the sense that the sum at the right hand of \eqref{ru} is finite. However, in the countable case, the sum may diverges, since the pre-image of \(\sigma^{-n}(x)\) can be infinite. Thus, the operator  \( \mathcal{L}_{\mathcal{F}}^{(n)} \) could be unbounded, and therefore, additional restrictions on \( \mathcal{F} \) will be required to ensure finiteness. In order to define an adequate domain for $\call_\calf^{(n)}$, let us introduce first the transfer operator associated to a measure $\mu$.
\begin{defi}\label{optt}
Let \( (X, \mathcal{A}, \mu) \) be a \(\sigma\)-finite measurable space, and let \( T\colon X \to X \) be a measurable, non-singular transformation. The map \( \widehat{T}\colon L^1(\mu) \to L^1(\mu) \) defined by
\[
\widehat{T}_{\mu}\phi := \frac{d(\mu_\phi \circ T^{-1})}{d\mu},
\]
where \(d\mu_{\phi}:=\phi\, d\mu\), is called the {\bf transfer operator} of the map \(T\).
\end{defi}
Proposition  2.3 of Sarig \cite{SarLect}
establishes that if $f \in L^1(\mu)$, then  $\widehat{T} f  \in L^1(\mu)$ is the unique function  that satisfies 
 \begin{equation}\label{prot}
 \int \varphi \cdot \widehat{T} f \, d \mu = \int (\varphi \circ T) f \, d \mu, \quad \quad \forall\varphi \in L^{\infty}(\mu).
 \end{equation}
  
Moreover, $\widehat T$ is a  linear  bounded operator  with $\|\widehat{T}\|_{1} = 1$. The following lemma characterizes the transfer operator associated to $\sigma^n$,  $n \geq 1$.

\begin{Lema}\label{p22}
Let $\Sigma$ be a countable Markov shift and let  $\nu\in\calm(\Sigma)$ be a   non-singular measure. For every  $n \geq 1$ and  $f \in L^1(\nu)$, the transfer operator of $\sigma^n$ is given  by
\begin{equation}\label{TransN}
(\widehat{\sigma_{\nu}^n} f)(x) = \sum_{\sigma^n y = x} \frac{d \nu}{d (\nu \circledcirc \sigma^n)} (y) f(y) ~ \quad \nu \text{-a.e.}
\end{equation}
In particular
\begin{equation}\label{protpart}
(\widehat{\sigma_{\nu}^n} \mathbbm{1}_{\Sigma})(x)=\sum_{\sigma^n y = x} \frac{d \nu}{d (\nu \circledcirc \sigma^n)} (y) = 1~ \quad \nu \text{-a.e.}
\end{equation}
\end{Lema}

\begin{proof}
  We follow the same strategy as Proposition 2.4 from \cite{SarLect}. Given $n \geq 1$ fixed, it suffices to verify that (\ref{prot}) holds, with $\widehat{\sigma_{\nu}^n}$ as in the right-hand side of \eqref{TransN}. Denoting $g_{n,\nu}(y)=\frac{d \nu}{d (\nu \circledcirc \sigma^n)}$,  for $\varphi \in L^{\infty}(\nu)$ we have that
\begin{eqnarray*}
\int \varphi(x) \sum_{\sigma^ny = x} g_{n,\nu}(y) f(y) d \nu(x) 
&=& \int \varphi(x) \sum_{\underline{w} \in S^n} \mathbbm{1}_{\sigma^{n}[\underline{w}]}(x)g_{n,\nu}(\underline{w}x) f(\underline{w}x)~ d\nu(x)\\
&=& \sum_{\underline{w} \in S^n} \int_{\sigma^{n}[\underline{w}]} (\varphi \circ \sigma^n)(\underline{w}x) g_{n,\nu} (\underline{w}x) f(\underline{w}x)  d \nu(x).
\end{eqnarray*}
Since $g_{n,\nu}d (\nu \circledcirc \sigma^n)=d\nu$, from the above identity and equation \eqref{92} we obtain
\begin{eqnarray*}
 \sum_{\underline{w} \in S^n} \int_{\sigma^{n}[\underline{w}]} (\varphi \circ \sigma^n)(\underline{w}x) g_{n,\nu}(\underline{w}x)f(\underline{w}x)d \nu(x)&=&\int (\varphi \circ \sigma^n)(x) f(x) g_{n,\nu}(x)  d (\nu \circledcirc \sigma^n)(x)\\
&=& \int (\varphi \circ \sigma^n)(x) f(x) d\nu(x).
\end{eqnarray*}
Thus \eqref{protpart} follows directly from \eqref{prot} and \eqref{TransN}, concluding the proof.
\end{proof}

The following lemma identifies the class of functions for which the $n$-th Ruelle operators are well defined almost everywhere.

\begin{Lema}\label{opr}
Let $\Sigma$ be a countable Markov shift, let  $\mathcal{F}=(\phi_n)_{n \geq 1}$ be an almost additive sequence on $\Sigma$  and let  $\nu\in\calm(\Sigma)$ be an almost $(\calf, \lambda)$-conformal measure for some $\lambda > 0$. Then, the $n$-th Ruelle operator $\call_{\calf}^{(n)} : L^1(\nu)\to L^1(\nu)$  satisfies
\begin{equation}\label{caract-dual}
        \int \big(\mathcal{L}_{\mathcal{F}}^{(n)} f\big)(x)\, d\nu(x)
        \;=\; e^{\pm C}\,\lambda^{n}\!\int f(x)\, d\nu(x),
        \qquad  {f\in L^{1}_{+}(\nu),}\; n\ge 1.
\end{equation}
Consequently
$||\call_{\calf}^{(n)}f||_{L^1(\nu)} = e^{\pm C} \lambda^{n}||f||_{L^{1}(\nu)}$, for every ${f\in L^{1}_{+}(\nu).}$
\end{Lema}
\begin{proof}
    Since $\nu$ is an almost $(\calf, \lambda)$-conformal, we deduce a connection between the $n$-th Ruelle operator and the transfer operator of ${\sigma^n}$  by
\begin{equation}\label{transf-ruelle}
\call_{\calf}^{(n)}f(x)=e^{\pm C}\lambda^{n}(\widehat{\sigma_{\nu}^n} f)(x).  
\end{equation}
In fact, if $\nu$ is an almost $(\calf, \lambda)$-conformal measure, from equation \eqref{prot} and Lemma \ref{p22}, for {$f \in L^{1}_{+}(\nu)$} we have
\begin{equation*}
\call_{\calf}^{(n)}f(x)=\sum_{\sigma^n y = x} e^{\phi_n(y)} f(y)=e^{\pm C}\lambda^{n}\sum_{\sigma^n y = x} \frac{d \nu}{d (\nu \circledcirc \sigma^n)} (y) f(y)=e^{\pm C}\lambda^{n}(\widehat{\sigma_{\nu}^n} f)(x).
\end{equation*}
Since $\widehat{\sigma_{\nu}^n} f \in L^1(\nu)$, by the relation \eqref{transf-ruelle} we automatically get that $\call_{\calf}^{(n)} f \in L^{1}(\nu)$
for every {$f\in L_+^1(\nu)$ and} $n \ge 1$. Finally, by choosing $\varphi \equiv 1$ and $T=\sigma^n$ in \eqref{prot}, we have
\begin{equation*}
\int \call_{\calf}^{(n)} f \, d\nu
= e^{\pm C}\lambda^{n}\int \widehat{\sigma_{\nu}^n} f \, d\nu
= e^{\pm C}\lambda^{n}\int f \, d\nu,
\end{equation*}
concluding the proof.
\end{proof}

\begin{defi}
   If $\nu\in\mathcal{M}(\Sigma)$  satisfies \eqref{caract-dual}, then is called an {\bf almost eigen-measure} of $\mathcal{L}_{\mathcal{F}}$.  
\end{defi}

Let $\mathcal{F}=(\phi_n)_{n\ge 1}$ be an almost additive sequence on $\Sigma$ and let $\nu\in\calm(\Sigma)$. Note that identity \eqref{92} implies 
\begin{equation}\label{ident-1}
    \int f(x)\,e^{\phi_n(x)}\,d(\nu \circledcirc \sigma^{n})(x)
    = \int (\call_{\calf}^{(n)} f)(x)\,d\nu(x).
\end{equation}
Indeed,  from \eqref{92}, for $n \geq 1$ {and every $f : \Sigma \rightarrow\mathbb{R}^{+}$ measurable} we deduce 
   	\begin{eqnarray*}
   		\int f(x)e^{\phi_n(x)}d(\nu\circledcirc  \sigma^n)(x)
   		&=&\int \sum_{\underline{w} \in S^n} \mathbbm{1}_{\sigma^n[\underline{w} ]}(x)f(\underline{w}  x)e^{\phi_n(\underline{w}  x)}d\nu(x)\nonumber\\
   		&=&\int \sum_{\sigma^ny=x}f(y)e^{\phi_n(y)}d\nu(x)\nonumber\\
   		&=&\int(\call_{\calf}^{(n)}f)(x)d\nu(x).
   	\end{eqnarray*}

The following lemma establishes the equivalence between almost conformal measures and almost eigen-measures.

 \begin{Lema}\label{caract-conforme}
   	Let $\Sigma$ be a  topologically transitive Markov shift and let   $\mathcal{F}=(\phi_n)_{n \geq 1}$ be an almost additive sequence on $\Sigma$. Then  $\nu\in\mathcal{M}(\Sigma)$ is  almost-$(\mathcal{F},\lambda)$-conformal  if, and only if, $\nu$ is an almost eigenmeasure of  $\call_\calf$.
   \end{Lema}

   \begin{proof}
   It suffices to prove the only if part. Suppose that $\nu$ satisfies (\ref{caract-dual}). Let $(A_i)_{i\geq 1}$ be a partition of  $\Sigma$ such that  $\nu(A_i)<\infty$ for every  $i\geq 1$. Given a measurable set $E$, from (\ref{ident-1}) we get
   $$\nu(E\cap A_i)=e^{\pm C}\lambda^{-n}\nu\left(\call_{\calf}^{(n)}(\mathbbm{1}_{E\cap A_i})\right)=e^{\pm C}\lambda^{-n}\int_{E\cap A_i}e^{\phi_n(x)}d(\nu\circledcirc  \sigma^{n})(x).$$
 By summing over $ i \geq 1$ we get equation \eqref{def-conformal}, and the proof is finished.
   \end{proof}

\begin{remark} Let us state some technical inequalities concerning the \( n \)-th Ruelle operator, which will be used in the rest of this paper:
\begin{enumerate}[label=\roman*)]
    \item {For every non negative and bounded function $f \in L^1(\nu)$, } the sequence $\left(\call_{\calf}^{(n)}f\right)_{n \geq 1}$ satisfies the  identity
     \begin{align}\label{19} \call_{\calf}^{(n)}\left(\call_{\calf}^{(\ell)}{f}\right)= e^{\pm C} \call_{\calf}^{(n+\ell)} {f}, \quad  n \geq 1,  \ell \geq 1.
    \end{align}
    This follows directly from the definition of the \( n \)-th Ruelle operator and the almost additivity of \( \mathcal{F} \). In fact
    \begin{equation*}  \call_{\calf}^{(n)}\left(\call_{\calf}^{(\ell)}{f}\right)(x)=\sum_{\sigma^{n+\ell}y=x} e^{\phi_n(y)+\phi_\ell \circ \sigma^n (y)}{f(y)}=e^{\pm C}\sum_{\sigma^{n+\ell}y=x} e^{\phi_{n+\ell}(y)}{f(y)}.
    \end{equation*}   
    \item For each \( x \in [a] \) and \(n \geq 1 \), it holds
 \begin{equation}\label{rt1b}
Z_n(\calf,a)= K^{\pm 1}\left(\call_{\calf}^{(n)}\mathbbm{1}_{[a]}\right)(x), 
\end{equation}
where $K = \exp\left( \sup_{n \geq 1} \operatorname{Var}_{n+1}(\phi_n) \right) < \infty$.\\
Indeed, we can establish a bijection between $\{y\in[a]\mid \sigma ^{n}y=x\}$ and $\{z\in[a]\mid \sigma^{n}z=z\}$ given by  $\left(y_0,y_1,\dots,y_{n-1},x_0^{\infty}\right) \mapsto\left(y_0,\dots,y_{n-1}\right)_{per}$. Therefore, we can derive
\begin{equation*}
Z_n(\calf,a)=\sum_{\sigma^n x=x}e^{\phi_n(x)}\mathbbm{1}_{[a]}(x)= K^{\pm 1}\sum_{\sigma^ny=x}e^{\phi_n(y)}\mathbbm{1}_{[a]}(y)= K^{\pm 1}\left(\call_{\calf}^{(n)}\mathbbm{1}_{[a]}\right)(x). 
\end{equation*}
    \item If $\Sigma$ is topologically transitive,  for every pair $a,b\in S$, there exist ${n_1,n_2\in\mathbb{N}}$ and a pair of strictly positive constants $C^{\prime},C^{\prime \prime}$ such that for all $n>n_1$ the next identity holds
      \begin{equation}\label{remarkab}
        C^{\prime} Z_{n-n_1}(\calf,a)\leq Z_{n}(\calf,b)\leq C^{\prime\prime} Z_{n+n_2}(\calf,a)
      \end{equation}
(for further details,  see  Proposition 2.1 form \cite{iomi} or  pages 32-33 from \cite{SarLect}). The above identity automatically implies that recurrence properties are independent of the symbol $a \in S$.
\item For every \( b \in S \), there exist \( n_1, n_2 \in \mathbb{N} \) and \( C'_1, C''_2 > 0 \) such that if \( x \in [b] \) and \( n > n_1 \), it holds that  
\begin{equation}\label{25}
  C^{\prime}_1 \lambda^{-(n - n_1)} Z_{n - n_1}(\mathcal{F}, a)
  \leq \widehat{\sigma_{\nu}^n}\mathbbm{1}_{[a]}(x)
  \leq C^{\prime\prime}_2 \lambda^{-(n + n_2)} Z_{n + n_2}(\mathcal{F}, a).
\end{equation}
This follows from equations~\eqref{transf-ruelle}, \eqref{rt1b}, and \eqref{remarkab}.
\item  For every $b\in S$ and $x \in [a]$, there exist  $n_1,n_2\geq 1$ and $C_1,C_2>0$ such that for  $n>n_1$ it holds 
\begin{equation}\label{ineq-L-Z}
        C_1 Z_{n-n_1}(\calf,a)\leq (\call_{\calf}^{(n)}\mathbbm{1}_{[b]})(x)\leq C_2 Z_{n+n_2}(\calf,a).
\end{equation}
\end{enumerate}

\end{remark}
\section{Existence of almost conformal measures and almost eigen-functions}\label{2.3}
\subsection{Existence of  almost conformal measure}
Let \((\Omega, \mathcal{A}, \nu)\) be a $\sigma$-finite measure space.  
A non-singular map \( T \) is called \emph{conservative} (or equivalently, the measure \(\nu\) is said to be conservative with respect to \(T\))  
if every  \( W \in\mathcal{A} \) such that the sets \(\{ T^{-n}W \}_{n \ge 0}\) are pairwise disjoint satisfies  
\( W = \emptyset \) or \( W = X \) mod~\(\nu\). Conservative transformations are those that satisfy the Poincaré recurrence Theorem in the $\sigma$-finite case  (see Theorem~2.1 in~\cite{SarLect}). The following lemma characterizes conservative measures on transitive Markov shifts. 

\begin{Lema}\label{caract-conser}
 Let $\Sigma$ be a topologically transitive countable Markov shift,  let $\mathcal{F}=(\phi_n)_{n \geq 1}$ be a Bowen almost additive sequence on $\Sigma$ and let 
 $\nu$ be an almost-$(\mathcal{F},\lambda)$-conformal measure. Then $\nu$ is conservative, if and only if $\sum_{n \geq 1}\lambda^{-n}Z_n(\calf,a)=\infty$ for some $a\in S$. In other words, the sequence $\calf$ is $\lambda$-recurrent.
\end{Lema}
\begin{proof}
The proof is inspired by Theorem 2.2 and Proposition 2.5 from \cite{SarLect}. These rely on the following  statement: the shift map $\sigma$ is conservative if there exist a  non-negative $f \in L^1(\nu)$ such that $\sum_{n \geq 1} \widehat{\sigma_{\nu}^n} f$ diverges almost everywhere. Conversely, $\sigma$ is non conservative, if there exist a  non-negative $f \in L^1(\nu)$ such that $\sum_{n \geq 1} \widehat{\sigma_{\nu}^n} f$ converges almost everywhere.

Suppose that \(\sum_{n \geq 1} \lambda^{-n} Z_n (\calf, a) = \infty\) for some $a\in S$. Inequality (\ref{25}) implies \(\sum_{n \geq 1} \widehat{\sigma_{\nu}^n}\mathbbm{1}_{[a]} = \infty\) almost everywhere, and hence $\sigma$ is conservative since $\nu([a])<\infty$.

Conversely, suppose that $\sum_{n \geq 1}\lambda^{-n}Z_n(\calf,a)<\infty$ for some $a\in S$. By equation (\ref{25}), we can choose a constant $C_{ab}$ such that $\sum_{n \geq 1} (\widehat{\sigma_{\nu}^n}\mathbbm{1}_{[a]})(x)\leq C_{ab}$ for  $x\in[b]$. Now fix $b\in S$ satisfying $\nu([b]) >0$ and choose a sequence $( \varepsilon_a )_{a \in S}$ of nonnegative numbers such that $\sum_{a \in S} \varepsilon_a C_{ab} < \infty$ and $\sum_{a \in S} \varepsilon_a \nu([a]) < \infty$, which is possible because $\nu$ is finite over cylinders. The function $f := \sum_{a \in S} \varepsilon_a \mathbbm{1}_{[a]}$ is non-negative and belongs to $L^1(\nu)$. Thus, for $x \in [b]$ a.e., we get
$$\sum_{n \geq 1} \widehat{\sigma_{\nu}^n}f = \sum_{n \geq 1}\sum_{a\in S} \varepsilon_a \widehat{\sigma_{\nu}^n}\mathbbm{1}_{[a]} \leq \sum_{a \in S} \varepsilon_a C_{ab} < \infty.$$ 
Since $\nu([b]) > 0$, we verify that $\nu$ is non-conservative, concluding the proof.
\end{proof}

\begin{teo}\label{teo-automedida}
Let $\Sigma$ be a transitive topological Markov shift and let 
$\mathcal{F}=(\phi_n)_{n \ge 1}$ be a Bowen almost-additive sequence on $\Sigma$.
\begin{enumerate}
    \item If there exists an almost-conformal measure for $\mathcal{F}$, then the Gurevich pressure 
    $P_G(\mathcal{F})$ is finite (for some, and henceforth for all, $a\in S$).
    \item Conversely, if $P_G(\mathcal{F})
    $ is finite and $\mathcal{F}$ is 
    $\exp(P_G(\mathcal{F}))$-recurrent, then there exists an almost-conformal measure for $\mathcal{F}$.
\end{enumerate}
\end{teo}

\subsection*{Proof of Theorem \ref{teo-automedida}} The strategy is inspired in the proof of  Theorem 2.9 from \cite{SarLect}. To prove the necessity, let  $\nu\in\calm(\Sigma)$ be an almost-$(\calf,\lambda)$-conformal measure and let $a\in S$ such that  $\nu([a])>0$. From Lemma~\ref{opr}, it follows that
    \begin{equation}\label{rt1}
    \int \call_{\calf}^{(n)}\mathbbm{1}_{[a]}~d\nu=\lambda^n e^{\pm C}\int \mathbbm{1}_{[a]}~d\nu.  
    \end{equation}
From the previous equation and recalling that $Z_n(\mathcal{F}, a)$ is constant on $[a]$,  we can take the integral over $[a]$ in \eqref{rt1b} to deduce
    $$Z_n(\calf,a)\nu([a])=\int_{[a]}Z_n(\calf,a)d\nu\leq K\lambda^n\int e^{C}\mathbbm{1}_{[a]}~d\nu=M\lambda^n\nu([a]),$$
with $M=Ke^C$. Hence
    $$P_G(\calf)=\limsup_{n\to\infty}\frac{1}{n}\log Z_n(\calf,a)\leq \log \lambda<\infty$$
as desired. To prove the sufficiency, we now fix $\lambda:=\exp(P_G(\calf))$,  $a \in S$ and a periodic point $x_a \in [a]$ with period $p_a>0$.  We also define the sequence of real numbers
\begin{eqnarray}
  a_n &:=& \sum_{k=1}^{n} \lambda^{-k} Z_k(\mathcal{F}, a), \quad n \geq 1, \label{conver1} 
  \end{eqnarray}
  and the sequence of measures
  \begin{eqnarray}
  \nu_n^b &:=& \frac{1}{a_n} \sum_{k=1}^n \lambda^{-k} \sum_{\sigma^k y = x_a} e^{\phi_k(y)} \mathbbm{1}_{[b]}(y) \delta_y, \quad  b \in S, n \geq 1, \label{conver2}
\end{eqnarray}
which are supported on \( [b] \).  Observe that the finiteness of the pressure  implies that
\begin{equation}\label{Z-limitado}
  \lambda^{-n} Z_n(\mathcal{F}, a) \leq M \quad 
\end{equation}
uniformly on  $n \geq 1$.  Consequently 
\begin{equation}\label{lim-1}
   \lim_{n \to \infty} \frac{a_{n+1}}{a_n} = 1 .
\end{equation}
From the recurrence condition we obtain  
\begin{equation}\label{converge-Z*}
   \sum_{n \ge 1} \lambda^{-n}\, Z_n^{*}(\mathcal{F},a) < \infty .
\end{equation}
Indeed, note that  
\[
Z_n(\mathcal{F},a)
   = (K^{2}e^{C})^{\pm 1}
     \bigl(
        Z_n^{*}(\mathcal{F},a)
        + \sum_{k=1}^{n-1} Z_k^{*}(\mathcal{F},a)\, Z_{\,n-k}(\mathcal{F},a)
     \bigr).
\]
Since   \(\sum_{n \ge 1} Z_n^{*}(\mathcal{F},a)\, x^{n} \leq \sum_{n \ge 1} Z_n(\mathcal{F},a)\, x^{n}\), both series are convergent for $x \in (0,\lambda^{-1})$ and moreover  
\[
\frac{\sum_{n \ge 1} Z_n(\mathcal{F},a)\, x^{-n}}
     {\sum_{n \ge 1} Z_n^{*}(\mathcal{F},a)\, x^{-n}}
   = (K^{4}e^{2C})^{\pm 1}\!
     \Bigl(
       1 + \sum_{n \ge 1} Z_n(\mathcal{F},a)\, x^{-n}
     \Bigr).
\]
Hence, \( \sum_{n \ge 1} Z_n^{*}(\mathcal{F},a)\, x^{-n} < K^{4}e^{2C} \) uniformly for \( x \in (0,\lambda^{-1}) \) and \eqref{converge-Z*} holds.

The remainder of the proof is organized as follows: given $b \in S$ fixed, Claims~\ref{part1} and~\ref{part2} will be used to establish the tightness of the sequence \( (\nu_n^b)_{n \geq 1} \). By applying Helly-Prokhorov’s Theorem jointly with a diagonal argument, we can construct a subsequence \( (n_k)_{k \geq 1} \) such that \( \nu_{n_k}^b \rightarrow \nu^b \) for every \( b \in S \) in the weak$^{\star}$ topology. Finally, in Claim~\ref{part3}, we will show that  \( \nu := \sum_{b \in S} \nu^b \) is an almost-eigenmeasure of \( \mathcal{L}_\mathcal{F} \) and henceforth, \( \nu \) is an almost-\((\mathcal{F}, \lambda)\)-conformal measure.
      
      \begin{claim}\label{part1} Given $b \in S$ and $n \geq 1$ fixed,   the measure $\nu^b_n$ is finite. In addition
      $$0<\liminf_{n\rightarrow\infty} \nu^b_n(\Sigma)\leq
      \limsup_{n\rightarrow\infty} \nu^b_n(\Sigma)<\infty.$$ 
      \end{claim}
\begin{proof}[Proof of Claim \ref{part1}]  From equations \eqref{conver1} \eqref{conver2} and  the technical inequality  \eqref{ineq-L-Z}, we have for  $n>n_1$ that
       \begin{equation*}
        \lambda^{-n_1}C_1\frac{a_{n-n_1}}{a_n}\leq \nu^b_n([b])\leq C_2\lambda^{n_2}\frac{a_{n+n_2}}{a_n},
       \end{equation*}
       so $\nu_n^b$ es finite. Recalling equation \eqref{lim-1}, by letting $n \to \infty$ we deduce
       $$0<\lambda^{-n_1}C_1\leq\liminf_{n\rightarrow\infty} \nu^b_n([b])\leq
        \limsup_{n\rightarrow\infty} \nu^b_n([b])\leq C_2\lambda^{n_2}<\infty$$
and the proof  is complete. 
\end{proof}

 For the symbol \( a \in S \) fixed at the beginning, we consider the set \( A_a := \{x \in [a] \mid x_n = a \text{ infinitely often}\} \). For each $x \in A_a$ and $n \geq 2$, we define the $n$-th return time to $[a]$ recursively as
\[
\tau_n(x) := \tau_1\left( \sigma^{\tau_1(x) + \cdots + \tau_{n-1}(x)}(x) \right),
\]
where the first return time is given by $\tau_1(x) := \inf\{n \geq 1 \colon \sigma^n  x \in [a]\}$.  For any finite sequence \((k_1, \dots, k_m)\), we define the \emph{admissible return set} to the symbol \(a\) as 

\[
\Lambda_a(k_1, \dots, k_m) := \left\{ x \in [a] \colon \tau_j(x) = k_j \text{ for all } j \leq m \right\}.
\]
We also define the corresponding partition sum
\[
Z^*_{k_1, \dots, k_m}(\mathcal{F}, a) := \sum_{\sigma^{k_1 + \cdots + k_m} x = x} e^{\phi_{k_1 + \cdots + k_m}(x)} \cdot \mathbbm{1}_{\Lambda_a(k_1, \dots, k_m)}(x).
\]
In order to estimate sums over admissible decompositions associated with admissible return times, we make use of the almost sub-multiplicative structure of the weighted sums \( Z^*_{k_1,\dots,k_m}(\mathcal{F},a) \). More precisely, since $K = \exp\left( \sup_{n \geq 1} \operatorname{Var}_{n+1}(\phi_n) \right) < \infty,$ 
the Bowen property of \( \mathcal{F} \) implies 
\begin{equation} \label{Z-Z*}
\sum_{k_1 + \cdots + k_m = k} Z^*_{k_1 + \cdots + k_i}(\mathcal{F}, a) \cdot Z^*_{k_{i+1} + \cdots + k_m}(\mathcal{F}, a) = (K^2 e^C)^{\pm 1} Z_k(\mathcal{F}, a).
\end{equation}

\begin{claim}\label{part2} For every $b\in S$,  $\varepsilon>0$, there exists a compact set  $F\subset \Sigma$ such that
     $$\sup_{n\geq 1}\nu_n^b(\Sigma\setminus F)<\varepsilon.$$
In other words, for every $b \in S$ fixed, the sequence $(\nu_n^b)_{n\geq 1}$ is tight.
\end{claim}

The following technical lemma establishes the Claim~\ref{part2} for the particular case when $b=a$, that is, the symbol fixed at the beginning.
  
\begin{Lema}\label{Lema2a}
For every \( \varepsilon > 0 \), there exists a compact set \( F_a \subset [a] \) such that
$$\sup_{n\geq 1}\nu_n^a\big(\Sigma \backslash F_a \big)<\varepsilon.$$
\end{Lema}
\begin{proof}
For an arbitrary sequence \( (n_i)_{i \geq 1} \), let us define $
\mathcal{R}(n_1,n_2,\cdots):=\{x\in [a]:~ \tau_i(x)\leq n_i \text{ for all } i\geq 1\}$ and $\mathcal{S}(n_1,n_2,\cdots):=\{x\in [a]:~ \tau_i(x)= n_i \text{ for all } i\geq 1\}.$
Each set \( \mathcal{S}(k_1, k_2, \dots) \) may be regarded as a \emph{skeleton}, describing the configurations whose return times are fixed at \( k_i \), for all \( i\geq 1 \). We note that these two sets are related by
\begin{equation}\label{R-S}
\mathcal{R}(n_1, n_2, \dots) = \bigsqcup_{\substack{k_i \leq n_i \\ \text{for all } i \geq 1}} \mathcal{S}(k_1, k_2, \dots).
\end{equation}
The sets appearing at the right hand side in \eqref{R-S} are disjoint, since each skeleton corresponds to a distinct assignment of return times. This decomposition allows us to control the measure of \( \mathcal{R}(n_1, n_2, \dots) \) by estimating it skeleton by skeleton. The proof of the lemma is based on the following two steps.\\

\noindent{\it Step 1:} Given $\varepsilon>0$,   there exists a sequence  $(n_i)_{i\geq 1}$ satisfying 
$$\sup_{n\geq 1}\nu_n^a\big(\Sigma \backslash \mathcal{R}(n_1,n_2,\cdots)\big)<\varepsilon.$$
Indeed, assume that \( (n_i)_{i \geq 1} \) is an increasing sequence of integers such that \( n_i \geq p_a \), for all \( i \geq 1 \). From (\ref{conver2}) and (\ref{Z-Z*}), it follows that
\begin{equation*}
\begin{split}
\nu_n^a \left( \Sigma \setminus \mathcal{R}(n_1, n_2, \dots) \right)
&\leq \sum_{i = 1}^\infty \nu_n^a \left(\tau_i > n_i \right)
= \sum_{i = 1}^\infty \sum_{k = 1}^n \frac{1}{a_n} \lambda^{-k}
\sum_{\substack{\sigma^k y = x_a,  \\ y_0 = a}} e^{\phi_k(y)} \mathbbm{1}_{\left\{ \tau_i > n_i \right\}}(y)\\
&= \sum_{i = 1}^\infty \frac{1}{a_n} \sum_{k = n_i + 1}^{n} \lambda^{-k}
\sum_{\substack{k_1 + \dots + k_N = k, \\ k_j > n_i,\ 1 \le j \le N}}
Z_{k_1,k_2,\ldots,k_N}^{*}(\calf,a)\\
&\leq  KM^2 \sum_{i=1}^\infty \sum_{k = n_i + 1}^{n} \frac{1}{a_n} \lambda^{-k}
\sum_{\substack{k_1 + \cdots + k_N = k, \\ k_j > n_i,\ N \leq k}} Z_{k_1,\dots,k_{i+1}}^{*}(\calf,a)
Z_{k_i}^{*}(\calf,a) Z_{k_{i+1},\dots,k_N}^{*}(\calf,a)\\
&\leq K^2M^3 \sum_{i=1}^\infty \sum_{k_i = n_i + 1}^{n} \lambda^{-k_i} Z_{k_i}^{*}(\calf,a)
\left(
\frac{1}{a_n} \sum_{k = k_i}^{n} \lambda^{-(k - k_i)} Z_{k - k_i}(\calf, a)
\right)\\
&\leq K^2M^3 \sum_{i=1}^\infty \left( \sum_{k_i = n_i + 1}^{n} \lambda^{-k_i} Z_{k_i}^{*}(\calf,a) \right).
\end{split}
\end{equation*}

By (\ref{converge-Z*}), we can choose \( (n_i)_{i\geq 1} \)  satisfying
$\sum_{k_i > n_i} \lambda^{-k} Z_{k_i}^{*}(\calf,a) < \varepsilon K^{-2} M^{-3}2^{-i},$
and Step 1 is showed.\\


\noindent{\it Step 2:} Let \( \varepsilon > 0 \) and let \( (n_i)_{i \geq 1} \) be the sequence defined in Step 1. There exists a compact set \( F_a \subset [a] \) such that, if \( k_i \leq n_i \),  \( i \geq 1 \) and \(n \geq 1 \), then
\begin{equation}\label{paso2}
\nu_n^a\big(F_a^c \cap \mathcal{S}(k_1, k_2, \dots)\big) 
\leq \varepsilon \, \nu_n^a\big(\mathcal{S}(k_1, k_2, \dots)\big).
\end{equation}
Here we outline the main idea. For each \( k > 1 \) and \( N > 0 \), define
\[
\Theta_a(k; N) := \left\{ x \in [a] : \tau_1(x) = k \text{ and } x_i > N \text{ for some } 1 \leq i \leq k \right\},
\]  
and
\[
Z_k^*(N) := \sum_{\sigma^k x = x} e^{\phi_k(x)} \cdot \mathbbm{1}_{\Theta_a(k; N)}(x),
\]
which is finite. Since \( \Theta_a(k; N) \) becomes smaller as \( N \to \infty \), it follows that \( Z_k^*(N) \to 0 \) monotonically. Thus, for every index \( i \), we choose a suitable \( N_i \in \mathbb{N} \) such that:
\begin{enumerate}
    \item \( N_1 \) is greater than all the coordinates of \( x_a \) (this is possible because \( x_a \) is periodic);
    \item \( N_1 < N_2 < N_3 < \cdots \);
    \item for every \( k \leq n_i \), we have that
    \begin{equation}\label{Z-e}
        Z_k^*(N_i) \leq \varepsilon 2^{-i} Q Z_k^*(\calf,a);
    \end{equation}
\end{enumerate}
where \( Q \) is a suitable constant. Note that the last item holds because \( Z_k^*(N) \to 0 \) as $N \to \infty$. Once the sequence \( (N_i)_{i \geq 1} \)  is constructed, we define the compact set
\[
F_a:= \left\{ x \in [a] : x_i \leq N_i \text{ for all } i\geq 1 \right\}.
\]
Following an argument analogous to Step 1, and using the Bowen almost additive property of the sequence \( \mathcal{F} \) together with (\ref{Z-Z*}) and (\ref{Z-e}), the next inequality can be verified
\[
\nu_n^a\big(F^c_a \cap \mathcal{S}(k_1, k_2, \dots)\big)
\le \varepsilon\,\nu_n^a\big(\mathcal{S}(k_1, k_2, \dots)\big).
\]
From Step 2 and equation \eqref{R-S}, it follows that
\begin{eqnarray*}
    \nu_n^a(\Sigma\setminus F_a)&=&\nu_n^a\left(F^c_a\cap \mathcal{R}(n_1,n_2,\ldots)^c\right)+ 
                       \nu_n^a\left(F^c_a\cap \mathcal{R}(n_1,n_2,\cdots)\right)\\
                       &\leq&\varepsilon+\sum_{\substack{(k_i)_{i \geq 1}\colon k_i\leq n_i\\ \textrm{ for all } i \geq 1}}\nu_n^a\big(F^c_a\cap \mathcal{S}(k_1,k_2,\ldots)\big)\\
                       &\leq &\varepsilon+\varepsilon\sum_{\substack{(k_i)_{i \geq 1}\colon k_i\leq n_i\\ \textrm{ for all } i \geq 1}}\nu_n^a\big(\mathcal{S}(k_1,k_2,\cdots)\big)\\
                       &=&\varepsilon\left(1+\sup_{n\geq 1}\nu_n^a([a])\right),
\end{eqnarray*}
and thus the proof of Lemma~\ref{Lema2a} is complete.
\end{proof}
\begin{proof}[Proof of Claim \ref{part2}.]  As $\Sigma$  is topologically transitive, for an admissible word $\underline{w}=w _1\dots w_{n_0-1}$ such that
$a\underline{w}b$ is admissible we consider the bijective mapping \( I_{a\underline{w}} : [b] \to [a] \) defined by \( I_{a\underline{w}}(y) = a\underline{w}y \) satisfying
\begin{equation}\label{compo}
\nu_n^b \leq C_{ab} \, \nu_{n+n_0}^a \circ I_{a\underline{w}}, \quad n \geq 1.
\end{equation}
Indeed, we consider a Borel set \( B \subset [b] \) and we put \( A = I_{a\underline{w}}(B) \). Then,
\begin{align*}
 \begin{aligned}
  \call_{\calf}^{(k)}(\mathbbm{1}_B)(x_a)&=\sum_{\sigma^k y=x_a}e^{\phi_k(y)}\mathbbm{1}_B(y)= \sum_{\sigma^{k+n_0}\xi=x_a}e^{\phi_k \circ\sigma^{n_0}(\xi)}\mathbbm{1}_A(\xi)
  \end{aligned}
  \end{align*}
{  From the almost additivity property, we have $\phi_k \circ\sigma^{n_0}(\xi) \leq C+\phi_{n_0+k} (\xi)-\phi_{n_0} (\xi)$. Note that every $\xi \in A$ starts with the fixed admissible word $a\underline{w}$, so $\phi_{n_0}(\xi)$ is bounded uniformly over $A$ in the sense that  $e^{C-\phi_{n_0}(\xi)} \leq C_{a b}^0$ for some constant $C_{a b}^0>0$ depending only on $a$ and $b$. Thus }
  \begin{equation*}
    \call_{\calf}^{(k)}(\mathbbm{1}_B)(x_a)                  \leq C_{ab}^{0}\sum_{\sigma^{k+n_0}\xi=x_a}e^{\phi_{k+n_0}(\xi)}\mathbbm{1}_A(\xi)= C_{ab}^{0}\call_{\calf}^{(k+n_0)}(\mathbbm{1}_A)(x_a),
 \end{equation*}
 consequently
\begin{align}
  \nu_n^b(B)&=\frac{1}{a_n}\sum_{k=1}^n\lambda^{-k}\call_{\calf}^{(k)}\big(\mathbbm{1}_B\big)(x_a) \nonumber\\
           &\leq C_{ab}^{0}\frac{\lambda^{n_0}}{a_n}\sum_{k=1}^{n+n_0}\lambda^{-k}\call_{\calf}^{(k)}\mathbbm{1}_A(x_a)\nonumber\\
           &= C_{ab}^{0}\lambda^{n_0}\frac{a_{n+n_0}}{a_n}\nu_{n+n_0}^a(A)\nonumber\\
           &:=C_{ab}\nu_{n+n_0}^a\big(I_{a\underline{w}}(B)\big). \label{248}
\end{align}
The statement of Claim \ref{part2} is itself a consequence of Lemma \ref{Lema2a}. In fact,   for every  \( \varepsilon > 0 \),  we can choose an appropriate sequence \((N_i)_{i \geq 1} \) such that the compact set $$F_a=F(N_1,N_2,\ldots) := \left\{ x \in [a] : x_i \leq N_i \text{ for all } i \geq 1 \right\}$$
satisfies $\sup_{n \geq 1}\nu_n^a\big(\Sigma \setminus F_a\big) < \varepsilon$.  We point out that this sequence must satisfy $N_{n_0}\geq b$ and $
N_i \geq w_i$ for $i=1,\ldots,n_0-1$. This choice is guaranteed  by taking $N_i$ large enough. We define 
$$F(\xi_1,\xi_2,\ldots) := \left\{ x \in [b] : x_i \leq \xi_i \text{ for all } i \geq 1 \right\},$$
where $\xi_i=N_{i+n_0}$ for $i\geq 1$. Recalling that $\nu_n^b$ is supported on $[b]$, by using \eqref{248} we deduce
\begin{align*}
 \begin{aligned}
  \nu_n^b\big(\Sigma\backslash F(\xi_1,\xi_2,\cdots) \big)&\leq C_{ab}\nu_{n+n_0}^a\left( I_{a\underline{w} }\big([b]\backslash F(\xi_1,\xi_2,\cdots)\big)\right)\\
&=C_{ab}\nu_{n+n_0}^a\left( I_{a\underline{w} }\big(\{y \in[b] :  y_i>N_{i+n_0} \textrm{ for some } i \geq 0\}\big)\right)\\
&=C_{ab}\nu_{n+n_0}^a\big(\{a\underline{w} y\in[a] :  y_i>N_{i+n_0} \textrm{ for some } i \geq 0\}\big)\\
&\leq C_{ab}\nu_{n+n_0}^a\big(\Sigma\backslash F_a\big)\leq C_{ab}\varepsilon,
 \end{aligned}
\end{align*}
concluding the proof.
\end{proof}

\begin{claim}\label{part3} There exists an  almost-$(\calf,\lambda)$-conformal measure.
\end{claim}
\noindent{\it Proof.} By Claims~\ref{part1} and~\ref{part2}, together with a diagonal argument, for every $b \in S$ fixed we guarantee the existence of a subsequence  of measures \( (\nu_{n_k}^b)_{k \geq 1} \) that converges in the weak$^\star$ topology to a measure, denoted by  \( \nu^b \). Defining $\nu=\sum_{b\in S}\nu^b$ , we only need to prove  
     \begin{equation}\label{af3-1}
         \int \call_{\calf}^{(n)}f~d\nu=e^{\pm C}\lambda^n\int f~d\nu
     \end{equation}
for every measurable function $f \in L^{1}(\nu)$. Following standard arguments of measure theory, the above identity will be showed first for  $f=\mathbbm{1}_{[\underline{w}]}$, where $[\underline{w}]$ is an arbitrary  cylinder. Given $n \geq 1$  fixed, we have
     \begin{align}
  \nu\big(\mathbbm{1}_{\{x_0<N\}}\call_{\calf}^{(n)}\mathbbm{1}_{[\underline{w}]}\big)%
                    &=\sum_{b\in S}\lim\limits_{k\rightarrow\infty}\nu^b_{n_k}\big(\mathbbm{1}_{\{x_0<N\}}(\call_{\calf}^{(n)}\mathbbm{1}_{[\underline{w}]})\big)\nonumber\\
                    &=\sum_{b< N}\lim\limits_{k\rightarrow\infty}\frac{1}{a_{n_k}}\sum_{j=1}^{n_k}\lambda^{-j}\big(\call_{\calf}^{(j)}\big(\mathbbm{1}_{\{x_0<N\}}(\call_{\calf}^{(n)}\mathbbm{1}_{[\underline{w}]})\mathbbm{1}_{[b]}\big)(x_a)\nonumber\\
                    &=\lim\limits_{k\rightarrow\infty}\frac{1}{a_{n_k}}\sum_{j=1}^{n_k}\lambda^{-j}\big(\call_{\calf}^{(j)}\big(\mathbbm{1}_{\{x_0<N\}}(\call_{\calf}^{(n)}\mathbbm{1}_{[\underline{w}]})\big)(x_a).\label{autova}
\end{align}
On the other hand, when $j \geq 1$, $n \geq 1$ is fixed, we have
\begin{align*}
 \begin{aligned}
  \call_{\calf}^{(j)}\big(\mathbbm{1}_{\{x_0<N\}}(\call_{\calf}^{(n)}\mathbbm{1}_{[\underline{w}]})\big)(x_a)&=\sum_{\sigma^j y=x_a}e^{\phi_j(y)}\mathbbm{1}_{\{x_0<N\}}(y)\bigg(\sum_{\sigma^n \xi =y}e^{\phi_n(\xi)}\mathbbm{1}_{[\underline{w}]}(\xi)\bigg)\\
    &=\sum_{\sigma^{j+n}\xi=x_a}e^{\phi_j \circ \sigma^n(\xi)+\phi_n(\xi)}\mathbbm{1}_{\{x_n<N\}}(\xi)\mathbbm{1}_{[\underline{w}]}(\xi)\\
    &=e^{\pm C}\call_{\calf}^{(j+n)}\big(\mathbbm{1}_{\{x_n<N\}} \mathbbm{1}_{[\underline{w}]}\big)(x_a).
 \end{aligned}
\end{align*}
Replacing in  (\ref{autova}) 
\begin{align}
\nu\big(\mathbbm{1}_{\{x_0<N\}}\call_{\calf}^{(n)}\mathbbm{1}_{[\underline{w}]}\big)&= e^{\pm C}\lim\limits_{k\rightarrow\infty}\frac{1}{a_{n_k}}\sum_{j=1}^{n_k}\lambda^{-j}\big(\call_{\calf}^{(j+n)}\big(\mathbbm{1}_{\{x_n<N\}}.\mathbbm{1}_{[\underline{w}]}\big)\big)(x_a)\nonumber\\
            &=e^{\pm C}\lim\limits_{k\rightarrow\infty}\frac{\lambda^n}{a_{n_k}}\sum_{j=n+1}^{n_k+n}\lambda^{-j}\big(\call_{\calf}^{(j)}\big(\mathbbm{1}_{\{x_n<N\}} \mathbbm{1}_{[\underline{w}]}\big)\big)(x_a)\nonumber.
\end{align}
Combining \eqref{Z-limitado} and \eqref{ineq-L-Z} we get
$$0\leq\lambda^{-j}\big(\call_{\calf}^{(j)}\big(\mathbbm{1}_{\{x_n<N\}}.\mathbbm{1}_{[\underline{w}]}\big)\big)(x_a)\leq C_2\lambda^{-j}Z_{j+n_2}(\calf,a)\leq MC_2\lambda^{n_2},$$
uniformly on $j \geq 1$, hence 
\begin{eqnarray*}    \nu\big(\mathbbm{1}_{\{x_0<N\}}\call_{\calf}^{(n)}\mathbbm{1}_{[\underline{w}]}\big)&=& e^{\pm C}\lim\limits_{k\rightarrow\infty}\frac{\lambda^n}{a_{n_k}}\sum_{j=1}^{n_k}\lambda^{-j}\big(\call_{\calf}^{(j)}\big(\mathbbm{1}_{\{x_n<N\}}.\mathbbm{1}_{[\underline{w}]}\big)\big)(x_a)\\
    &=&e^{\pm C}\lambda^n\nu\left(\mathbbm{1}_{\{x_n<N\}}.\mathbbm{1}_{[\underline{w}]}\right).
\end{eqnarray*}
Since $\lim_{N \to \infty}\mathbbm{1}_{\{x_0<N\}}=\lim_{N \to \infty}\mathbbm{1}_{\{x_n<N\}}=\mathbbm{1}_{\Sigma}$ monotonically, from the monotone convergence theorem it follows
$$\nu\big(\call_{\calf}^{(n)}\mathbbm{1}_{[\underline{w}]}\big)=e^{\pm C}\lambda^n\nu\big(\mathbbm{1}_{[\underline{w}]}\big), \quad n \geq 1.$$
Recalling that $[\underline{w}]$ is arbitrary and that the cylinders form a basis for the Borel \( \sigma \)-algebra,  the above identity directly implies \eqref{af3-1}, 
concluding  the proof. 

\subsection{Existence of almost eigenfunctions}
\begin{defi}\label{d5}
 Let $\Sigma$ be a countable Markov shift and let  ${\mathcal{F}=(\phi_n)_{n \geq 1}}$ be an almost additive sequence on $\Sigma$.  We say that  $h\colon\Sigma\to\mathbb{R}$ is an {\bf almost eigenfunction} of ${(\call_\calf^{(n)})_{n \geq 1}}$ if there exists $\lambda>0$ such that 
   \begin{eqnarray}\label{33}
\call_{\calf}^{(n)}h=e^{\pm C}\lambda^{n}h
\end{eqnarray}
holds for every $n \geq 1$.
\end{defi}
\begin{teo}\label{teoh}
    Let $\Sigma$ be a  topologically transitive countable Markov shift and let  ${\mathcal{F}=(\phi_n)_{n \geq 1}}$ be an almost additive sequence on $\Sigma$ such that $\lim_{k \to \infty}\sup_{n \geq 1}\Var_{n+k}(\phi_n)=0$. If $P_G(\calf)<\infty$ and $\calf$ is  recurrent for $\lambda=e^{P_G(\calf)}$, then there exists a continuous and strictly positive  almost eigenfunction $h$ of ${(\call_\calf^{(n)})_{n \geq 1}}$.  
    Moreover, if $\nu\in\calm(\Sigma)$ is an almost-eigenmeasure of  ${(\call_\calf^{(n)})_{n \geq 1}}$, we have one of the following
    \begin{enumerate}
        \item If $\calf$ is $\lambda$-positively recurrent, then $\int h d\nu<\infty$;
        \item If $\calf$ is $\lambda$-null recurrent, then $\int h d\nu=\infty$.
    \end{enumerate}
\end{teo}
\begin{proof} We follow the same steps as  Proposition 3.4 from \cite{SarLect}. Recalling the notation $a_N = \sum_{n=1}^{N} \lambda^{-n} Z_n(\mathcal{F}, a)$,
we consider the sequence of functions
\begin{equation}\label{h}
 h_N:=\frac{1}{a_N}\sum_{n=1}^N\lambda^{-n}\call_{\calf}^{(n)}\mathbbm{1}_{[a]}, ~N \geq 1.
\end{equation}
From~\eqref{ineq-L-Z}, there exist positive constants \( C_1, C_2 > 0 \) and non-negative integers \( n_1, n_2 \) such that
      \begin{equation*}
        C_1Z_{n-n_1}(\calf,a)\leq \call_{\calf}^{(n)}\mathbbm{1}_{[a]}(x)\leq C_2 Z_{n+n_2}(\calf,a)  , \quad \quad  \forall~~x \in [b],~~ n>n_1.
      \end{equation*}
By multiplying  the above identity by $\lambda^{-n}$, summing  over $n_1 \leq n \leq N$ and dividing by $a_N$, we get 
\begin{equation*}
    C_1 \frac{a_{N-n_1}}{a_N}\leq h_N-\frac{a_{n_1-1}}{a_N}h_{n_1-1}\leq C_2 \frac{a_{N-n_2}}{a_N} \quad \textrm{for every } N> n_1.
\end{equation*}
Since $\lim_{N \to \infty}\frac{a_{N+1}}{a_N}=1$,  from the above equation it follows
\begin{equation*}
    C_1 \leq \liminf_{N \to \infty} h_N(x) \leq \limsup_{N \to \infty} h_N(x) \leq C_2, \quad x \in [b].
\end{equation*}
Thus, we can find $0<\overline{C}_1<\overline{C}_2<\infty$ such that
\begin{equation}\label{fN}
\overline{C}_1\leq h_N(x)\leq \overline{C}_2, \quad \quad x \in [b].
\end{equation}
  Henceforth, the sequence    $(\log\left(h_N\right))_{N>n_1}$ is uniformly bounded on $[b]$. In addition, from a direct calculus we can verify

$$0\leq\Var_k\left(\log h_N\right)\leq \sup_{n \geq 1}\left(\Var_{n+k}(\phi_n)\right)\stackrel{k\rightarrow\infty}{\longrightarrow}0.$$
Consequently,  $(\log\left(h_N\right))_{N>N_b}$ is equi-continuous in $[b]$, and the Arzela-Ascoli Theorem guarantees the existence of a limit that converges uniformly on compact subsets of  $[b]$. Note that \eqref{fN} directly implies that the limit is bounded away from zero and infinity. Since the alphabet is at most countable,  we can obtain a subsequence, namely  $h_{N_{k^\prime}}$, such that $\lim_{k^\prime \to \infty} h_{N_{k^\prime}}=h$ for some limiting function $h$, uniformly on compacts.
In order to prove  that $h$ is an almost eigenfunction, from equation \eqref{19} and a direct calculus it holds
\begin{eqnarray*}
    \call_{\calf}^{(n)}h_N&=&\frac{1}{a_N}\sum_{k=1}^N\lambda^{-k}\call_{\calf}^{(n)}\left(\call_{\calf}^{(k)}\mathbbm{1}_{[a]}\right)\\
    &=&e^{\pm C}\lambda^n\frac{1}{a_N}\sum_{k=n+1}^{N+n}\lambda^{-k}\call_{\calf}^{(k)}\mathbbm{1}_{[a]}\\
    &=&e^{\pm C}\lambda^n\left(\frac{a_{N+n}}{a_N}h_{N+n}-\frac{a_n}{a_N}h_n\right).
\end{eqnarray*}
Since $\lim_{N \to \infty}a_N=\infty$ and $\lim_{N\to\infty}\frac{a_{N+n}}{a_N}=1$, equation \eqref{33} is deduced by letting $N \to \infty$. This proves the first part of the theorem.

Now, if $\nu$ is an almost eigenmeasure, let us define the measure $d\mu=hd\nu$. The second part of the theorem is equivalent to state that $\mu(\Sigma)<\infty$ if and only if $\calf$ is positive recurrent. From Lemma \ref{caract-conforme} we know that $\nu$ is an almost-$(\calf, \lambda)$-conformal measure. On the other hand, Lemma \ref{opr} implies that the operator \({\call_{\calf}^{(n)} : L^1(\nu)\to L^1(\nu)}\) is bounded. Thus
\begin{eqnarray}\label{30}
    \call_{\calf}^{(n)}(fh)(x)=\sum_{\sigma^n y =x}e^{\phi_n(y)}(fh)(y)
=e^{\pm C}\lambda^n\sum_{\sigma^n  y=x}\frac{d\nu}{d(\nu\circledcirc  \sigma^n)}(y)(fh)(y).
\end{eqnarray}
We get from Lemma \ref{p22} and Definition \ref{optt} the following
\begin{eqnarray}\label{31}
    \sum_{\sigma^n y=x}\frac{d\nu}{d(\nu\circledcirc  \sigma^n)}(y)(fh)(y)=\left(\widehat{\sigma^{n}_{\nu}}fh\right)(x). 
\end{eqnarray}
Observe that   equation \eqref{prot} implies $ \int \varphi \cdot \widehat{T} f \, d \mu = \int (\varphi \circ T) f \, d \mu$ for $\varphi \in L^{\infty}(\mu)$.  Then 
\begin{equation}\label{proth}
 \int   (\widehat{\sigma^{n}_{\nu}} f h ) \, d \nu = \int  f h  \, d \nu = \int f d \mu = \int (\widehat{\sigma^{n}_{\mu}} f) d \mu . 
 \end{equation}
Since $\widehat{\sigma_\nu^n}=\call_{\calf}^{(n)}$ 
(see \eqref{transf-ruelle}), we have 
$$\left(\widehat{\sigma_\mu^n} f\right)(x)=e^{\pm C}\lambda^{-n}h^{-1} \call_{\calf}^{(n)}(hf)(x).$$
It is important to point out that \(d\mu=hd\nu\) is not necessarily \(\sigma\)-invariant. However, we have $\mu(f\circ \sigma)=e^{\pm 2C}\mu(f)$ for $f\in L^1(\mu)$. Indeed
\begin{eqnarray*}
    \int f\circ\sigma d\mu&=&e^{\pm C}\lambda^{-1}\int \call_{\calf}^{(1)}(f\circ \sigma h)d\nu=e^{\pm C}\lambda^{-1}\int f \call_{\calf}^{(1)}(h)d\nu\\
    &=&e^{\pm 2C}\int fhd\nu=e^{\pm 2C}\int fd\mu.
\end{eqnarray*}

Let \( \varphi_a(x) := \mathbbm{1}_{[a]}(x) \inf\{n \geq 1 \mid \sigma^n(x) \in [a] \} \). Since  \( h \) is uniformly bounded away from zero and infinity on $[a]$, we can choose some constant \( Q>0 \) such that \( Q^{-1} \leq h(x) \leq Q \) on \([a]\). Thus
\begin{eqnarray*}
\mu(\varphi_a = k) &=& \int \mathbbm{1}_{\{\varphi_a = k\}} \, d\mu 
= \int \widehat{\sigma_\mu^k}\left(\mathbbm{1}_{\{\varphi_a = k\}}\right) \, d\mu \\
&=& e^{\pm C}\int \lambda^{-k} h^{-1} \mathcal{L}_{\calf}^{(k)} \left(h \mathbbm{1}_{\{\varphi_a = k\}}\right) \, d\mu=e^{\pm C}\int_{[a]} \lambda^{-k} h^{-1} \mathcal{L}_{\calf}^{(k)} \left(h \mathbbm{1}_{\{\varphi_a = k\}}\right) \, d\mu \\
&=&\lambda^{-k} Q^{\pm 2}e^{\pm C} \int_{[a]} \mathcal{L}_{\calf}^{(k)} \left(\mathbbm{1}_{\{\varphi_a = k\}}\right) \, d\mu = \lambda^{-k} Q^{\pm 2} e^{\pm C} Z_k^*(\calf, a) \mu([a]).
\end{eqnarray*}
As $\mu([a])>0$, it follows that
\begin{eqnarray*}
\sum_{k \geq 1} k \lambda^{-k} Z_k^*(\calf, a) 
=\frac{Q^{\pm 2} e^{\pm C}}{\mu([a])} \sum_{k \geq 1} k \mu(\varphi_a = k)=\frac{Q^{\pm 2} e^{\pm C}}{\mu([a])} \int_{[a]} \varphi_a \, d\mu.
\end{eqnarray*}

Hence, \( \sum_{k \geq 1} k \lambda^{-k} Z_k^*(\calf, a) \) converges iff \( \int_{[a]} \varphi_a \, d\mu < \infty \).  Since the measure \(\mu\) is not $\sigma$-invariant, but it satisfies the estimate $\mu(f \circ \sigma) = e^{\pm 2C} \mu(f),~~\text{for all } f \in L^1(\mu),$ we obtain a Kac-type inequality of the form
\[
\int_{[a]} \varphi_a(x) \, d\mu(x)=e^{\pm 2C}\cdot \mu(\Sigma),
\]
and the proof of the theorem is finished.
\end{proof}
\section{Existence of almost Ruelle-Perron-Frobenius (RPF) measures and equilibrium measures  }\label{c3}

In this section, we provide our main results related to the existence of RPF measures and its connection with equilibrium measures. More precisely, in Theorem \ref{rpfg}  we show the existence of almost Ruelle-Perron-Frobenius measures for positive recurrent sequences; in Theorem \ref{t2} we show that an equilibrium measure must be almost RPF; whereas in Theorem \ref{obs9} we state the existence of at most one equilibrium measure. 

\begin{defi}
    Let $\mathcal{F}=(\phi_n)_{n \geq 1}$ be an almost additive sequence  on $\Sigma$. We say that $\mu\in\calm^1(\Sigma)$ is an \textbf{almost-RPF} measure of  $\mathcal{F}$ if  $d\mu=hd\nu$, where $\nu$ is an almost eigenmeasure of  $\call_\calf$ and $h$ is a strictly positive eigenfunction, that is, ${\call_{\calf}^{(n)}h=e^{\pm C}\lambda^nh}$,   $n \geq 1$. 
\end{defi}

\begin{teo}[RPF  for almost additive sequences]\label{rpfg}
      Let $\Sigma$ be a topologically transitive countable Markov shift and let  $\mathcal{F}=(\phi_n)_{n \geq 1}$ be a Bowen  almost additive  such that $\lim_{k \to \infty}\sup_{n \geq 1}\Var_{n+k}(\phi_n)=0$ on $\Sigma$. If $\calf$ is positive recurrent with $P_G(\calf)<\infty$, then there exist an almost RPF measure associated to $\calf$.
\end{teo}

\begin{proof}
This statement follows directly from the joint use of Theorems~\ref{teo-automedida} and~\ref{teoh}. Indeed, Theorem~\ref{teo-automedida} ensures the existence of almost $(\mathcal{F},\lambda)$-conformal measures~$\nu$ for a recurrent sequence of potentials. In this context,~$\nu$ behaves as an almost eigenmeasure of the Ruelle transfer operator~$\mathcal{L}_\mathcal{F}$, as characterized in Lemma~\ref{caract-conforme}. 
Moreover, Theorem~\ref{teoh} establishes the existence of an almost eigenfunction~$h>0$ for the operator sequence ~$(\mathcal{L}_\mathcal{F}^{(n)})_{n \geq 1}$, such that the weighted measure~$d\mu = h\,d\nu$ has finite total mass and, after normalization if needed, lies in the space of invariant probability measures~$\mathcal{M}_{\sigma}^1(\Sigma)$.
\end{proof}

\begin{teo}\label{t2}
Let $\Sigma$ be a topologically transitive countable Markov shift and let ${\mathcal{F}=(\phi_n)_{n \geq 1}}$ be a Bowen almost additive positive recurrent sequence on $\Sigma$ such that  such that $\lim_{k \to \infty}\sup_{n \geq 1}\Var_{n+k}(\phi_n)=0$, $\sup(\phi_1)<\infty$ and $P_G(\calf)<\infty$. If $\mu\in\calm^1 _\sigma(\Sigma)$ is an equilibrium measure of  $\calf$, then $\mu$ is an almost RPF measure.
\end{teo}
Previous to the proof of Theorem \ref{t2} , we introduce  the notion of co-homology between almost additive sequences. 

\begin{defi}
    We say that two sequences of potentials $\calf=(\phi_n)_{n \geq 1}$ and $\mathcal{\bar{F}}=(\bar\phi_n)_{n \geq 1}$  are  \textbf{co-homologous} (and is denoted by $\calf\sim \mathcal{\bar{F}}$), if there exists  a potential $\Phi$ such that 
    $
\bar\phi_n=\phi_n+\Phi-\Phi\circ \sigma^n
$
for every $n \geq 1$.
\end{defi}

\begin{prop}\label{p8}
    Let $\calf\sim \mathcal{\bar{F}}$ be two co-homologous sequences.  Then $\calf$ is almost additive if and only if  $\bar\calf$ is almost additive. In addition, if $\calf$ is Bowen, then $P_G(\bar\calf)=P_G(\calf)$.
\end{prop}
\begin{proof}
Since the sequences are co-homologous, we have $\bar\phi_n=\phi_n+\Phi-\Phi\circ \sigma^n$ for some potential $\Phi$. From a direct calculus, we get that the sequence $\Phi_n:=\Phi-\Phi \circ \sigma^n$ is additive, so
\begin{align*}        \bar\phi_{n+m}&=\phi_{n+m}+\Phi_{n+m}
        =(\phi_{n}+\phi_{m}\circ\sigma^{n}\pm C)+\Phi_n+\Phi_m
=\bar\phi_{n}+\bar\phi_{m}\circ\sigma^{n}\pm C.
    \end{align*}
To prove the equivalence of their Gurevich pressures, observe that for every periodic point, that is, $\sigma^n x=x$, we have $\Phi_n(x):=\Phi(x)-\Phi \circ \sigma^n(x)=0$, so $\bar \phi_n(x)=\phi_n(x)$, therefore
\begin{equation*}
P_G(\bar\calf)=\lim_{n\to\infty}\frac{1}{n}\log\sum_{\sigma^{n}x=x}e^{\bar\phi_n(x)}
     =\lim_{n\to\infty}\frac{1}{n}\log\sum_{\sigma^{n}x=x}e^{\phi_n(x)}
     =P_G(\calf),
\end{equation*}
concluding the proof.
\end{proof}

\begin{Lema}\label{l6}
Let $\Sigma$ be a topologically transitive countable Markov shift and let $\mathcal{F}=(\phi_n)_{n \geq 1}$ be a Bowen almost additive sequence  on $\Sigma$ with $P_G(\calf)<\infty$. If $\mathcal{F}$ is recurrent, there exist $\mathcal{\bar{F}}=(\bar\phi_n)_{n \geq 1}$ such that $\bar \calf  \sim \calf-P_G(\calf)$, with $P_G(\mathcal{\bar{F}})=0$ and {$\call_{\bar\calf}^{(n)}(\mathbbm{1}_{\Sigma})=e^{\pm C} \mathbbm{1}_{\Sigma}$} for every $n \geq 1$.
\end{Lema}

\begin{proof}
    Let $\Phi=\log(h)$, where $h$ is the function given in Theorem \ref{teoh}. Recalling that $\lambda=\exp(P_G(\calf))$, we define the sequence 
    \begin{equation}\label{normalized}
\bar\phi_n:=\phi_n+\Phi-\Phi\circ \sigma^n-\log(\l^n),
\end{equation}
    which is cohomologous to $\calf-P_G(\calf)$, in view of Proposition \ref{p8}. On the other hand, for every $y \in \Sigma$ such that $\sigma^n y= x$, we have $\Phi_n(y)=\Phi (y)-\Phi\circ \sigma^{n}(y)=\Phi(y)-\Phi(x)$, thus $e^{\bar \phi_n(y)}=\lambda^{-n}\frac{h(y)}{h(x)}e^{\phi_n(y)}$ and 
        \begin{eqnarray*}
        (\call_{\bar\calf}^{(n)}\mathbbm{1}_{\Sigma})(x)=\sum_{\sigma^n y =x}e^{\bar\phi_n(y)}
     =\frac{1}{\l^n h(x)}\sum_{\sigma^n y=x}e^{\phi_n(y)}h(y).
     \end{eqnarray*}
     Since  $(\call_{\calf}^{(n)}h)(x)= e^{\pm C}\lambda^{n}h(x)$,  the proof is finished.
\end{proof}

\subsection{Proof of Theorem \ref{t2}}
Our scheme is based on Theorems 1.1 and 1.2 of Buzzi \& Sarig \cite{buzi} (see also \cite{victor2,SarLect} for a more detailed version). Without loss of generality, we can assume $P_G(\mathcal{F})=0$. 
From Lemma \ref{l6}, we have a cohomologous sequence $\bar{\mathcal{F}}=(\bar{\phi}_n)_{n \geq 1}$ such that
$\mathcal{L}_{\bar{\mathcal{F}}}^{(n)}(\mathbbm{1}_{\Sigma})=e^{\pm C}\mathbbm{1}_{\Sigma}$, where $\Phi=\log(h)$ is strictly positive by Theorem \ref{teoh}. Hence, if $\mu$ is an equilibrium measure associated to $\mathcal{F}$, we only need to prove that $\nu=e^{-\Phi}\mu$ satisfies $\nu(\mathcal{L}_{\mathcal{F}}^{(n)}f)=e^{\pm C}\nu(f)$, $f \in L^{1}(\nu)$. For a sake of convenience,  the main steps will be separated into four claims: Claim \ref{aff1} verifies certain technical conditions of integrability; Claim \ref{aff2} characterizes the ergodic components of an equilibrium measure; Claim \ref{aff3} provides an analogue to Rokhlin's formula; and Claim \ref{aff4} establishes a formula for the logarithm of the Radon-Nikodym derivatives associated to the sequence $\mathcal{F}$. Once these four claims are showed, we are able to complete the proof.

    \begin{claim}\label{aff1}
        For every $n \geq 1$, the  functions $\phi_n,\bar\phi_n$ and $\Phi-\Phi\circ \sigma^n$ are in $L^1(\mu)$. In addition,
        $
\int (\Phi-\Phi\circ \sigma^n) ~ d\mu=0.
        $
    \end{claim}

    \begin{proof}
Since $\mu$ is an equilibrium measure and the sequence is almost additive,  we automatically get 
$$
-\infty<\int \lim _{n \rightarrow \infty} \frac{\phi_n}{n} d \mu \leq \int (\phi_1+C)d\mu<\infty.
$$
Since $\sup \phi_1<\infty$ we deduce that $\phi_1 \in L^1(\mu)$. From the inequality $|\phi_n|\leq nC+S_{n}|\phi_1|$, for $n \geq 1$ we get  $\phi_n \in L^1(\mu)$. Observe that $\bar\phi_n(x)\leq \overline{V}+C$ for $x \in \Sigma$ (which follows from the inequality $e^{\bar\phi_n(x)}\leq e^{\overline{V}}\call_{\bar\calf}^{(n)}(\mathbbm{1}_{\Sigma})(x)\leq e^{\overline{V}+C}$). Recalling that $\bar\phi_n-\phi_n=\Phi-\Phi\circ \sigma^n$, it holds 
\begin{eqnarray}\label{62}
\int (\bar\phi_n-\phi_n)~ d\mu=\int (\Phi-\Phi\circ \sigma^n)~ d\mu \in [-\infty,\infty).
   \end{eqnarray}
Let $\mu=\int \mu_P d\hat{\mu}(P)$ be the ergodic decomposition of $\mu$. Since ${\phi_n\in L^1(\mu)}$, then $\phi_n\in L^1(\mu_P)$ for  $\hat{\mu}$ almost every $P$, so $\bar\phi_n-\phi_n\in L^1(\mu_P)$ or $\bar\phi_n-\phi_n=-\infty$ for $\hat{\mu}$ almost every $P$. From Birkhoff's ergodic Theorem we have that for $\mu_P$ almost every $x\in\Sigma$  the limit
    \begin{eqnarray*}
        \int (\Phi-\Phi\circ \sigma^n)~  d\mu_P &=& \lim_{m\to\infty} \frac{1}{m} S_m(\Phi-\Phi\circ \sigma^n)(x). 
    \end{eqnarray*}
The sum at the right hand is telescopic, so 
 \begin{eqnarray*}
         \lim_{m\to\infty} \frac{1}{m} S_m(\Phi-\Phi\circ \sigma^n)(x) &=& \sum_{k=0}^{n-1}\lim_{m\to\infty} \frac{1}{m} (\Phi\circ \sigma^k-\Phi\circ \sigma^{k+m})(x)=0.
    \end{eqnarray*}
  Therefore, $\int (\Phi-\Phi\circ \sigma^n )~ d\mu_P=0$ for $\hat{\mu}$ almost  every $P$. Hence, $\int (\Phi-\Phi\circ \sigma^n )~ d\mu=0$ and from equation (\ref{62}) it follows that  $\bar\phi_n\in L^1(\mu)$.

\end{proof}

    \begin{claim}\label{aff2}
        There exist  a sequence of non-negative values $(p_i)_{i\in I}$, $I\subset \bn$,  such that $\sum_{i\in I} p_i{=1}$ and $\mu=\sum_{i\in I}p_i\mu_i$, where $\mu_i$ is an equilibrium measure of $\calf$. In addition, for every $i \in I$, there exists a symbol $a_i\in S$ such that $[a_i]$ is a ``sweep-out'' set,  i.e., for $\mu_i$-almost every $x\in\Sigma$,  $\sigma^n x \in[a_i]$ for some $n \geq 1$.

    \end{claim}

  \begin{proof} The same proof as \cite{victor2} applies, since this Claim does not depend on the almost additive condition.
  \end{proof}
    \begin{claim}\label{aff3}
    For every $i\in I$ fixed we have 
        $h(\mu_i)=- \int\log\left(\frac{d\mu_i}{d\mu_i\circledcirc  \sigma}\right)d\mu_i 
        $.
    \end{claim}
    \begin{proof}
From equation \eqref{85} and Rokhlin's formula, it suffices to show that  $H(\mu_i \mid \calp^{k})<\infty$,  $k\geq 1$, $i \in I$. We now fix  $i\in I$    and we choose $a_i$,  $\mu_i$ as in  Claim  \ref{aff2}. Let us denote ${\bar \sigma (x):=\sigma^{\ph_{[a_i]}(x)}(x)}$, 
 where ${\varphi_{[a_i]}(x)=\mathbbm{1}_{[a_i]}\inf\{n \geq 1 \mid \sigma^n(x)\in [a_i]\}}$
 (with the convention  $\varphi_{[a_i]}(x)=0$ if the infimum does not exist). For a measurable set $E\in \Sigma$ we denote 
 \begin{equation}\label{64}
      \bar{\mu}_i(E):=\mu_i(E\mid [a_i])=\frac{1}{\mu_i([a_i])}\int_{[a_i]} \mathbbm{1}_{E} ~ d\mu_i.
 \end{equation}
 Since $\mu_i$ is $\sigma$-invariant and that $\bar\sigma^{-1}[a_i]=\sigma^{-\ph_{[a_i]}}[a_i]=[a_i]$, we get that $\bar\mu_i$ is $\bar\sigma$-invariant. Let 
 $$\b=\{[a_i\x_1\cdots\x_{n-1}a_i],  n \geq 1, \x_k\not=a_i\}\setminus \{\emptyset\}$$ 
 be a partition of  $\Sigma$.  To prove that $H(\bar\mu_i \mid \b)<\infty$, let us define the Bernoulli measure 
 \begin{eqnarray}\label{3.8}
     \bar\mu_B^i\left(\bigcap_{j=0}^{n-1}\bar\sigma^{-j}[w_j]\right)=\prod_{j=0}^{n-1}\bar\mu_i([w_j]),
 \end{eqnarray}
    where $[w_j]\in\b$, $0\leq j \leq n-1$. Observe that $\bar\mu_B^i([\underline{w}])=\bar\mu_i([\underline{w}])$ if $[\underline{w}]\in\b$, so $\bar\mu_B^i$ is a  Bernoulli measure and therefore
\begin{equation}\label{eq16}
    h(\bar\mu_B^i)=H(\bar\mu_B^i\mid \b)=H(\bar\mu_i\mid\b).
\end{equation}
The problem is now reduced to prove $ h(\bar\mu_B^i)<\infty$. Defining the $\sigma$-invariant measure $\mu_B^i$ as
\begin{equation}\label{eq8}
    \mu_B^i(f)=\mu_i([a_i])\int \mathbbm{1}_{[a_i]}\left(\sum_{j=0}^{\ph_{[a_i]}-1}f \circ \sigma^j\right) d\bar\mu_B^i, 
\end{equation}
we verify that $\mu_B^i$ is a probability measure. In fact, by choosing $f=\mathbbm{1}_{\Sigma}$ we get
\begin{eqnarray*}
    \mu_B^i(\Sigma)=\mu_i([a_i])\int \mathbbm{1}_{[a_i]}\ph_{[a_i]} ~d\bar\mu_B^i 
    =\mu_i([a_i]) \sum_{[\w]\in\b}|\w|\bar\mu_B^i([\w]),
\end{eqnarray*}
where $\bar\mu_B^i([\underline{w}])=\bar\mu_i([\underline{w}])$,  $[\underline{w}]\in\b$. Hence,
 \begin{eqnarray*}
       \mu_i([a_i]) \sum_{[\w]\in\b}|\w|\bar\mu_B^i([\w]) =\mu_i([a_i]) \sum_{[\w]\in\b}|\w|\bar\mu_i([\w])
    =\mu_i([a_i])\int\ph_{[a_i]}~ d\bar\mu_i.
\end{eqnarray*}
From the definition of $\bar\mu_i$ in equation \eqref{64},  and Kac's formula we have
\begin{eqnarray*}    
   \mu_i([a_i])\int\ph_{[a_i]} ~d\bar\mu_i  =\int\ph_{[a_i]} ~d\mu_i  
     =\int \mathbbm{1}_{[a_i]}\left(\sum_{j=0}^{\ph_{[a_i]}-1}\mathbbm{1}_\Sigma \circ \sigma^j\right) ~d\mu_i =\mu_i (\Sigma)=1.
 \end{eqnarray*}

Since $\bar\mu_B^i$ is a Bernoulli measure, it follows that $\bar\mu_B^i$ is $\bar\sigma$-ergodic. Moreover, for every $\sigma$-invariant function $g$ we verify that the restriction $g\mid_{[a_i]}$ is $\bar\sigma$-invariant. By the ergodicity of $\bar\mu_B^i$, this implies that $g\mid_{[a_i]}$ is constant $\bar\mu_B^i$-almost everywhere, and consequently $g\mid_{[a_i]}$ is constant $\bar\mu_i$-almost everywhere. 

Recalling that $[a_i]$ is a sweep-out set for $\mu_i$, Kac's formula then yields that $g$ is constant $\mu_i$-almost everywhere. Furthermore, any measurable set of $\mu_i$-full measure, also has $\mu_B^i$-full measure. Hence $g$ is constant $\mu_B^i$-almost everywhere, and therefore $\mu_B^i$ is ergodic.

Let $\hat\phi = \phi_{\ph_{[a_i]}}$. Note that for every pair $x,y \in [\w]$,  $[\w] \in \b$, we have that
$$
||\hat \phi(y)|-|\hat \phi(x)||\leq|\hat \phi(y)-\hat \phi(x)| \leq  | \phi_{|\w|}(y)- \phi_{|\w|}(x)| \leq \Var_{|\w|}(\phi_{|\w|}) \leq \overline{V}<\infty.
$$
 Therefore  $|\hat \phi(x)| \in [ \phi_{|\w|}(x)-\overline{V},  \phi_{|\w|}(x)+\overline{V}]$ for  $x \in [\w]$. Hence, for every  $[\w]\in\b$, it holds

$$
\left|\frac{1}{\bar\mu_i([\w])} \int \mathbbm{1}_{[\w]}|\hat \phi| d\bar\mu_i -\frac{1}{\bar\mu_B^i([\w]) }\int \mathbbm{1}_{[\w]}|\hat \phi| d\bar\mu_B^i  \right| \leq 2 \overline{V}.
$$
Since $\bar\mu_i([\w])=\bar\mu_B^i([\w])$ , we deduce that $\hat \phi\in L^1(\bar\mu_i)$ if and only if $\hat \phi\in L^1(\bar\mu_B^i)$. To prove that $\hat \phi\in L^1(\bar\mu_i)$, observe that $|\phi_{\varphi[a_i]}| \leq \sum_{j=0}^{\varphi_{[a_i]-1}}(|\phi_1 \circ \sigma^j|+C)$. From Kac's formula and equation \eqref{64}, we obtain
 \begin{eqnarray*}     \int|\hat\phi|~d\bar\mu_i&=&\frac{1}{\mu_i([a_i])}\int \mathbbm{1}_{[a_i]}|\phi_{\ph_{[a_i]}}| d\mu_i
     \leq \frac{1}{\mu_i([a_i])}\int \sum_{j=0}^{\varphi_{[a_i]-1}}(|\phi_1 \circ \sigma^j|+C)d \mu_i\\
     &=&\int \left(|\phi_1|+C\right) d\mu_i \leq \frac{1}{p_i}\int \left(|\phi_1|+C\right) d\mu<\infty.
 \end{eqnarray*}
We observe that $\hat \phi\in L^1(\bar\mu_B^i)$ implies $\lim_{n \to \infty} \frac{1}{n}\int \phi_n d \mu_B^i<\infty$. Consequently $h(\mu_B^i)+\lim \frac{1}{n}\int \phi_n d \mu_B^i<\infty$ is finite. By the variational principle \eqref{pv}, we have
 $$h(\mu_B^i)+\lim_{n\to\infty} \frac{1}{n}\int \phi_n d \mu_B^i \leq P(\calf)=0.$$ 
In other words  $h(\mu_B^i)\leq -\lim_{n\to\infty} \frac{1}{n}\int \phi_n d \mu_B^i<\infty$. 
From Abramov diz formula (see p91 from \cite{SarLect}) it follows
$$
{h(\bar\mu_B^i)=\frac{1}{\mu_B^i([a_i])}h(\mu_B^i)<\infty},
$$
 and from equation(\ref{eq16}) we verify $H(\bar\mu_i\mid\beta)<\infty$.  Finally, from Rokhlin's formula and  the definition of $\bar {\mu}_i$  we get 
        \begin{eqnarray*}
        h(\bar\mu_i) 
            &=&-\int\log\left(\frac{d\bar\mu_i}{d\bar\mu_i\circledcirc  \bar\sigma}\right)d\bar\mu_i 
            =-\frac{1}{\mu_i([a_i])}\int\mathbbm{1}_{[a_i]}\left(\sum_{j=0}^{\varphi_{a_i}-1}\log\left(\frac{d\mu_i}{d\mu_i\circledcirc  \sigma}\right)\circ \sigma^{j}\right)d\mu_i. 
            \end{eqnarray*}
        On the other hand, the  Kac's formula implies
            \begin{eqnarray*}
            =-\frac{1}{\mu_i([a_i])}\int\mathbbm{1}_{[a_i]}\left(\sum_{j=0}^{\varphi_{a_i}-1}\log\left(\frac{d\mu_i}{d\mu_i\circledcirc  \sigma}\right)\circ \sigma^{j}\right)d\mu_i 
           =-\frac{1}{\mu_i([a_i])}\int\log\left(\frac{d\mu_i}{d\mu_i\circledcirc  \sigma}\right)d\mu_i. 
        \end{eqnarray*}
Since $\frac{1}{\mu_i([a_i])}h(\mu_i)=h(\bar\mu_i)$  the proof is finished. 
    \end{proof}
    
    \begin{claim}\label{aff4}
       {There exists a potential $\bar{\phi}$ such that for every $i\in I$, $n \geq 1$, the identity
        $
S_n \overline{\phi}=\log\left(\frac{d\mu_i}{d\mu_i\circledcirc  \sigma^n}\right)=\bar{\phi}_n \pm C
$ holds $\mu_i$-almost everywhere.
}
    \end{claim}
\begin{proof}
Let us define  $\bar\phi_{(i,n)}=\log\left(\frac{d\mu_i}{d\mu_i\circledcirc  \sigma^n}\right)$. From equation \eqref{protpart}, we get $\call_{\bar\calf_i}^{(n)}(\mathbbm{1}_{\Sigma})=\mathbbm{1}_{\Sigma}$, where $ \bar\calf_i=(\bar\phi_{(i,n)})_{n \geq 1}$ is an additive sequence. In fact
    \begin{eqnarray} \label{59}
        \call_{\bar\calf_i}^{(n)}(\mathbbm{1}_{\Sigma})(x)=\sum_{\sigma^n y=x}e^{\bar\phi_{(i,n)}(y)}=\sum_{\sigma^n y=x} \left(\frac{d\mu_i}{d\mu_i\circledcirc  \sigma^n}\right)(y)=\mathbbm{1}_{\Sigma}(x).
    \end{eqnarray}
Since $P(\calf)=0$, denoting $\lim_{n\to\infty}\frac{\bar \phi_n}{n}$ as $\bar \phi$,  from the variational principle  and Claim \ref{aff3} it follows
    \begin{eqnarray}\label{578}
        0&=&h(\mu_i)+\int \lim_{n\to\infty}\frac{\bar \phi_n}{n}  d\mu_i 
                :=\int \left( \bar \phi - \bar\phi_{(i,1)}\right)d\mu_i. \hspace{5cm} 
            \end{eqnarray}

We now set  $\bar{f}:=e^{\bar \phi-\phi_{(i,1)}}$. Since

$$\int \log (\bar f) d \mu_i=\int\left(\sum_{ \sigma y=x} e^{\phi_{(i,1)}(y)} \log (\bar f(y))\right) d \mu_i(x),$$
it holds
$$
\sum_{\sigma y=x} e^{\phi_{(i,1)}(y)} \log (\bar{f}(y)) \leq \log \left(\sum_{\sigma y=x} e^{\phi_{(i,1)}(y)} \bar{f}(y)\right)=\log \left(\sum_{\sigma y=x} e^{\bar \phi(y)}\right).
$$
Let us suppose that $\sum_{ \sigma y=x} e^{\bar \phi(y)} \leq 1$ for $\mu_i$-almost everywhere $x \in \Sigma$. This implies
$$0=\int \log (\bar{f}) d \mu_i=\int \log \left(\mathcal{L}_{\bar \phi} \mathbbm 1 \right) d \mu_i,$$ 
hence $\bar{f} \equiv 1$  $\mu_i$-a.e. In other words, $\phi_{(i,1)} \equiv \bar \phi$  $\mu_i$-a.e. and therefore 
$$\log\left(\frac{d\mu_i}{d\mu_i\circledcirc  \sigma^n}\right)=S_n \phi_{(i,1)}=S_n \bar \phi, \quad n \geq 1, \mu_i \textrm{ a.e. }$$ 
It left to prove 
\begin{equation}\label{boundL}
(\mathcal{L}_{\bar \phi}\mathbbm{1}_{\Sigma})(x)=\sum_{\sigma y=x} e^{\bar \phi(y)} \leq 1.
\end{equation}
Assume that  $$K_\delta^{(0)}:= \left \{ x \in \Sigma :  \sum_{\sigma y=x} e^{\bar \phi(y)}>1+2 \delta\right\}$$ 
has strictly positive mass, that is,  $\mu_i(K_\delta^{(0)})=2 \varepsilon>0$. Hence, there exists a compact set $K_\delta \subset K_{\delta}^{(0)}$ such that $\mu_i\left(K_\delta\right)>0$ and $(\mathcal{L}_{\bar \phi}\mathbbm{1}_{K_{\delta}})(x) \geq (1+\delta) \mathbbm{1}_{K_\delta}(x)$,  $x \in K_\delta$. This implies $(\mathcal{L}^n_{\bar \phi}\mathbbm{1}_{K_{\delta}})(x) \geq (1+\delta)^n \mathbbm{1}_{K_\delta}(x)$ and consequently $P_{G}(\bar \phi)= \lim_{n \to \infty} \frac{1}{n} \log ((\mathcal{L}^n_{\bar \phi}\mathbbm{1}_{K_{\delta}})(x) \geq \log (1+\delta)>0$. But $P_{G}(\bar \phi)=\sup \left\{h\left(\mu_i\right)+\int \phi d \mu_i\right\}=0$, which is a contradiction.
{
On the other hand, Theorem \ref{rpfg} jointly with  Lemma \ref{l6} implies that $\{\bar{\phi}_n\}_{n \geq 1}$ is positive recurrent and consequently, it has an almost-RPF measure, namely $\mu_{\bar{\calf}}$, satisfying $\mu_{\bar{\calf}}(\mathbbm{1}_{\Sigma})=1$. From its definition in Equation \eqref{def-conformal}, we get
\begin{equation*}
\frac{1}{n}\log \left(\frac{d \mu_{\bar{\calf}}}{d \mu_{\bar \calf}\circledcirc \sigma^n}\right)=\frac{\bar \phi_n}{n}\pm \frac{C}{n} \quad \quad \mu_{\bar \calf} \textrm{ -a.e.}
\end{equation*}
Denoting $\bar \phi_n^{\bar \calf}=\log \left(\frac{d \mu_{\bar{\calf}}}{d \mu_{\bar \calf}\circledcirc \sigma^n}\right)$, we have $S_n \bar \phi_1^{\bar \calf}=\bar \phi_n^{\bar \calf}$. Since $\frac{\bar \phi_n}{n} \in L^1(\mu_i)$, from the above equation, Proposition \ref{t3} and the Birkoff ergodic theorem it holds
\begin{equation*}
    \int \bar{\phi}_1^{\bar \calf}d \mu_i=\lim_{n \to \infty} \int \frac{1}{n}S_n \bar \phi_1^{\bar \calf}d \mu_i=\lim_{n \to \infty} \int \frac{\bar \phi_n}{n}d \mu_i=\int \bar \phi d \mu_i.
\end{equation*}
Now, from the variational principle we know that $\int \bar \phi d \mu_i=\int \bar \phi_{(i,1)}d\mu_i$, so $\int \bar{\phi}_1^{\bar \calf}d \mu_i=\int \bar \phi_{(i,1)}d\mu_i$ and consequently
\begin{equation*}
    0=\int (\bar \phi_1^{\bar \calf} - \bar \phi_{(i,1)})d \mu_i\leq \log \left( \int e^{\bar \phi_1^{\bar \calf} - \bar \phi_{(i,1)}}d \mu_i\right).
\end{equation*}
But
\begin{equation*}
    \int e^{\bar \phi_1^{\bar \calf} - \bar \phi_{(i,1)}}d \mu_i= \int \call_{\bar \phi_{(i,1)}}\left( e^{\bar \phi_1^{\bar \calf} - \bar \phi_{(i,1)}}\right)d \mu_i =\int \call_{\bar \phi_1^{\bar \calf}}\left (\mathbbm{1}_{\Sigma}\right)d \mu_i \leq \int d \mu_i=1.
\end{equation*}
Where the inequality $\call_{\bar \phi_1^{\bar \calf}}\left (\mathbbm{1}_{\Sigma}\right) \leq 1$ $\mu_i$ a.e, is obtained following the same arguments used in the proof of \eqref{boundL}. Thus
\begin{equation*}
    \int \log \left( e^{\bar \phi_1^{\bar \calf} - \bar \phi_{(i,1)}}\right)d \mu_i = \log \left(\int e^{\bar \phi_1^{\bar \calf} - \bar \phi_{(i,1)}}d \mu_i \right),
\end{equation*}
deducing that  $\bar \phi_1^{\bar \calf} - \bar \phi_{(i,1)}$ is constant a.e. In particular its value is $0$ since $ \int (\bar \phi_1^{\bar \calf} - \bar \phi_{(i,1)})d \mu_i=0$. Then
$$
S_n \bar \phi=S_n \bar \phi_{(i,1)}=S_n \bar \phi_1^{\bar \calf}=\bar \phi_n \pm C \quad \quad \mu_i \textrm{ a.e.}, 
$$
and the proof is finished.}
\end{proof}

{
\begin{Lema}\label{goodprop2}  For every $n \geq 1$,  $i \in I$ the next inequality applies
$$
\sup _{x \in \Sigma}\left|S_{n} \bar{\phi}(x)-\bar{\phi}_{n}(x)\right| \leq C \quad \mu_i \text { a.e. }
$$
\end{Lema}
\begin{proof}
Observe that
\begin{equation}\label{identities}
(\mathcal{L}_{\bar{\phi}}^{n} f)(x)=\sum_{\sigma^{n} y=x} e^{S_n \bar{\phi} (y)}f(y)=\sum_{\sigma^{n} y=x} e^{\bar{\phi}_n(y)+S_n\bar{\phi}(y)-\bar{\phi}_{n}(y)} f(y)=\mathcal{L}_{\bar{\mathcal F}}^{(n)}\left(e^{S_n \bar{\phi}-\bar{\phi}_{n}} f\right)(x)
\end{equation}
for every bounded and non negative measurable function $f$. Given $K >0$, let us define the measurable set 
$$
A_{K}=\left \{ x \in \Sigma:  S_n \bar{\phi}(x)-\bar{\phi}_{n}(x)>C+K\right\}.
$$
Recalling that $\mu_i$ is an almost eigenmeasure of $\calf$, it follows
\begin{equation}\label{ineqLs}
\mu_i(\mathcal{L}_{\bar{\phi}}^{n}\mathbbm{1}_{A_K})=
\mu_i \left (\mathcal{L}_{\bar{\mathcal{F}}}^{(n)}\left( e^{S_n \bar{\phi}-\bar{\phi}_n}\mathbbm{1}_{A_K} \right)\right)
\geq e^{C+K} \mu_i \left(\mathcal{L}_{\bar{\mathcal{F}}}^{(n)}\left( \mathbbm{1}_{A_K} \right)\right)
\geq e^{K}  \mu_i \left(\mathbbm{1}_{A_K}\right). 
\end{equation}
From Claim \ref{aff4} we know that  $\mu_i \left(\mathbbm{1}_{A_K}\right)=\mu_i\left(\mathcal{L}_{\bar{\phi}}^{n}\mathbbm{1}_{A_K}\right)$. Combining with \eqref{ineqLs} we  get
$$
\mu_i \left(\mathbbm{1}_{A_K}\right)=\mu_i\left(\mathcal{L}_{\bar{\phi}}^{n}\mathbbm{1}_{A_K}\right) \geq e^{K} \mu_i \left(\mathbbm{1}_{A_K}\right),
$$
 thus $\mu_i\left(\mathbbm{1}_{A_{K}}\right) = 0$ for every  $K>0$. Similarly, by taking
$$
B_{K}=\left\{x \in \Sigma: S_{n} \bar{\phi}(x)-\bar{\phi}_{n}(x)<-(C+K)\right\},
$$
from Equation \eqref{identities}  it holds
\begin{equation}\label{ineqLs2}
\mathcal{L}_{\bar{\phi}}^{n}\mathbbm{1}_{B_K}=
\mathcal{L}_{\bar{\mathcal{F}}}^{(n)}\left( e^{S_n \bar{\phi}-\bar{\phi}_n}\mathbbm{1}_{B_K} \right)
\leq e^{-(C+K)} \mathcal{L}_{\bar{\mathcal{F}}}^{(n)}\left( \mathbbm{1}_{B_K} \right). 
\end{equation}
 Since $\mu_i\left(\mathcal{L}_{\bar{\mathcal{F}}}^{(n)}\left( \mathbbm{1}_{B_K}\right)\right) \leq e^C \mu_i\left( \mathbbm{1}_{B_K}\right)
$, it follows that 
$\mu_i\left(\mathbbm{1}_{B_K}\right)=\mu_i\left(\mathcal{L}_{\bar{\phi}}^{n} \mathbbm{1}_{B_K}\right) \leq e^{-K} \mu_i \left(\mathbbm{1}_{B_K}\right)
$, 
which directly implies that $\mu_i\left(\mathbbm{1}_{B_K}\right)=0$. Henceforth,  the measurable set
$$
A:=\left \{ x \in \Sigma : |S_n\bar{\phi}(x)-\bar{\phi}_n(x)|>C\right \} = \bigcup_{k  = 1}^{\infty} \left(A_{\frac{1}{k}}\cup B_{\frac{1}{k}} \right) 
$$
fulfills $\mu_i(\mathbbm{1}_{A})=0$, and the proof is finished
\end{proof}
}

To conclude the main proof, observe that the measure $\nu_i=e^{-\Phi}\mu_i$ satisfies
\begin{eqnarray*}
    \nu_i\big(\call_{\calf}^{(n)}f\big)=\int e^{-\Phi(x)} \call_{\calf}^{(n)}f d\mu_i
    =\int \left(\sum_{\sigma^n y=x}e^{\phi_n(y)-\Phi(\sigma^n(y))}f(y)\right)  d\mu_i(x); \quad f \in {L_{+}^{1}(\nu)},
\end{eqnarray*}
where $\phi_n-\Phi\circ \sigma^n=\bar\phi_n-\Phi$. From the above equation we deduce
\begin{align} \label{65}
     \nu_i\big(\call_{\calf}^{(n)}f\big)&=\int \call_{\bar\calf}^{(n)}(e^{-\Phi}f)~ d\mu_i
   =\mu_i\big(  \call_{\bar\calf}^{(n)}(e^{-\Phi}f) \big).
\end{align}   
From Claim \ref{aff4} we know that $\mu_i$ is almost-$(\mathcal{\bar{\calf}},1)$-conformal, so
\begin{eqnarray}    \label{66}
    \mu_i\big(  \call_{\bar\calf}^{(n)}(e^{-\Phi}f) \big)=e^{\pm C} \mu_i (e^{-\Phi}f)
   =e^{\pm C} \nu_i(f).
\end{eqnarray}
Defining $\nu=\sum_{i\in I}p_i\nu_i$, from equations (\ref{65}),(\ref{66})  and recalling that $\nu_i\big(\call_{\calf}^{(n)}f\big)=e^{\pm C}\nu_i\big(f\big)$, $i\in I$, we get
$\nu\big(\call_{\calf}^{(n)}f\big)=e^{\pm C}\nu\big(f\big)$,  concluding the proof.

\subsection*{Existence of at most one equilibrium measure}
As we will see below, the existence of at most one equilibrium measure is a direct consequence of the following lemma.
\begin{Lema}\label{l10}
Let $\Sigma$ a topologically transitive countable Markov shift and let ${\mathcal{F}=(\phi_n)_{n \geq 1}}$ be a Bowen almost additive sequence such that  $\sup(\phi_1)<\infty$. If $\nu$ is an almost eigenmeasure of $\call_\calf$ finite over cylinders,  %
then $\nu$ is ergodic.
\end{Lema}
\begin{proof}
The  proof follows the same steps as Buzzi \& Sarig \cite{buzi} (see also \cite{victor2} and Theorem 2.3 from \cite{SarLect} for more details). Let us denote $[\underline{w}]=[w_0 \cdots w_{n-1}]$, $[\underline{w}^\prime]=[w_{n-1} w_1^{\prime}  \cdots w_{m-1}^{\prime}]$.  We will show first that the inequality
\begin{equation}\label{first}
\nu\left([\underline{w}] \cap \sigma^{-(n-1)}[ \underline{w}^\prime]\right)=\frac{e^{\pm (C+\overline{V})}}{\lambda^{n-1}}e^{\phi_{n-1}(x)}\nu([ \underline{w}^\prime])
\end{equation}
holds for $x \in [\underline{w}]$. Indeed
\begin{eqnarray}\label{second}
\nu\left([\underline{w}] \cap \sigma^{-(n-1)}[ \underline{w}^\prime]\right)&=&\frac{e^{\pm C}}{\lambda^{n-1}}\int \left(\call_\calf^{(n-1)} \mathbbm{1}_{[\underline{w}] \cap \sigma^{-(n-1)}[ \underline{w}^\prime]}\right)(x) d \nu(x)\\&=&\frac{e^{\pm C}}{\lambda^{n-1}}\int e^{\phi_{n-1}(\underline{w} x)} \mathbbm{1}_{[\underline{w}^\prime]}(x) d \nu(x)\\&=&\frac{e^{\pm (C+\overline{V})}}{\lambda^{n-1}} e^{\phi_{n-1}(\underline{w} y)}  \nu([\underline{w}^\prime]).
\end{eqnarray}
The last inequality applies since ${\phi_{n-1}(\underline{w} x)}={\phi_{n-1}(\underline{w} y)\pm \overline{V}}$ when $\underline{w} y \in [\underline{w}]$. Summing equation \eqref{first} over all the cylinders $[\underline{w}^\prime]$ taking the form $[w_{n-1}w_1^\prime \cdots w_{m-1}^{\prime}]$ it is verified 
\begin{equation}\label{firstn}
\nu([\underline{w}])=\frac{e^{\pm (C+\overline{V})}}{\lambda^{n-1}}e^{\phi_{n-1}(\underline{w}y)}\nu([w_{n-1}]). 
\end{equation} 
 As a direct consequence of the above equation  and \eqref{first} we get
$$
\nu\left([\underline{w}] \cap \sigma^{-(n-1)}[\underline{w}^\prime]\right) \geq e^{-2(C+\overline{V})} \frac{\nu([\underline{w}]) \nu([\underline{w}^\prime])} { \nu(\left[w_{n-1}\right])} .
$$
A monotone class argument shows that for every Borel set $E$
$$
\nu\left([\underline{w}] \cap \sigma^{-(n-1)} E\right) \geq e^{-2(C+\overline{V})} \frac{\nu([\underline{w}]) \nu\left(E \cap\left[w_{n-1}\right]\right)} {\nu(\left[w_{n-1}\right])} .
$$
In particular, if $E$ is an invariant set of positive measure, for every $\underline{w} \in\sigma$ it follows that
$$
\mathbb{E}_\nu\left(\mathbbm{1}_E \mid \alpha_0^{n-1}\right)(w):=\frac{\nu\left(\left[w_0, \ldots, w_{n-1}\right] \cap \sigma^{-(n-1)} E\right)}{\nu(\left[w_0, \ldots, w_{n-1}\right])} \geq e^{-2(C+\overline{V})} \frac{\nu\left(E \cap\left[w_{n-1}\right]\right)}{\nu(\left[w_{n-1}\right])} .
$$
By conservativity, the limit inferior at the right hand side as $n \rightarrow \infty$ is positive almost everywhere. The Martingale Convergence Theorem implies that $\mathbbm{1}_E>0$ a.e., so $E=\Sigma$ modulo $\nu$ and the proof finishes.
\end{proof}

\begin{teo}\label{obs9}
Let $\Sigma$ be a topologically transitive countable Markov shift and let ${\mathcal{F}=(\phi_n)_{n \geq 1}}$ be a positive recurrent Bowen almost-additive sequence on $\Sigma$  such that $\lim_{k \to \infty}\sup_{n \geq 1}\Var_{n+k}(\phi_n)=0$, $\sup(\phi_1)<\infty$ and $P_G(\calf)<\infty$. Then, there exist at most one equilibrium measure for $\calf$.
\end{teo}
\begin{proof}
From Theorem \ref{t2} we know that $\mu$ is an almost-RPF measure. Now, suppose  that we can find two mutually singular equilibrium measures, namely $\mu$ and $\mu^\prime$. Thus,  $\frac{\mu+\mu^\prime}{2}$ is a non-ergodic almost eigenmeasure,  contradicting Lemma \ref{l10}.
\end{proof}

We conclude this section providing an upper bound for  equilibrium measures.
\begin{prop}\label{700}
    Let $\Sigma$ be a topologically transitive countable Markov shift and let $\mathcal{F}$ be a Bowen almost additive and positive recurrent  sequence on $\Sigma$, with $\lim_{k \to \infty}\sup_{n \geq 1}\Var_{n+k}(\phi_n)=0$, $\sup(\phi_1)<\infty$ and $P_G(\calf)<\infty$. If $\mu\in\calm^1 _\sigma(\Sigma)$ is an equilibrium measure of  $\calf$, then the next inequality holds
    \begin{align}
            \frac{\mu([w_0\cdots w_{n-1}])}{\exp(\phi_n(\underline{w})-nP_G(\calf))}\leq \exp({C+\overline{V}}), \quad \underline{w} \in [w_0\cdots w_{n-1}], \quad n \geq 1, \label{IneqLemma15}
    \end{align}
    where $\overline{V}=\sup_{n\geq 1} \Var_n(\phi_n)$ and  $C>0$ is the almost-additive constant.
\end{prop}

\begin{proof}
From Theorem \ref{t2} we know that $\mu=hd\nu$,  where $\nu$ is an almost eigenmeasure  and $h>0$ satisfies $\call_\calf^{(n)} h =e^{\pm C}\lambda^n h$,  $n \geq 1$. For $\underline{w} \in [w_0 \cdots w_{n-1}]$ we have
$$
\call_{\calf}^{(n)}(h\uno_{[\underline{w}]})(x)=\sum_{\sigma^ny=x}e^{\phi_n(y)}h(y)\uno_{[\underline{w}]}(y)= e^{\phi_n(\underline{w}x)}h(\underline{w}x)\uno_{\sigma^n[\underline{w}]}(x).
$$
Integrating with respect to $\nu$
\begin{eqnarray}
    \lambda^n\mu\big([\underline{w}]\big)&=&\lambda^n\int (h \uno_{[\underline{w}]})(x)~d\nu(x)
    =e^{\pm C}\int \call_{\calf}^{(n)}(h\uno_{[\underline{w}]})(x)d \nu(x)\\
    &=&
    e^{\pm C}\int e^{\phi_n(\underline{w}x)}h(\underline{w}x)\uno_{\sigma^n[\underline{w}]}(x) d\nu(x)\label{67a}.
\end{eqnarray}
Since $(\phi_n)_{n \geq 1}$ is a Bowen sequence,  for $\underline{w} \in S^n$ and  $x,y\in \sigma^n [\underline{w}]$, $n \geq 1$, we have
\begin{align}\label{67}
      \phi_n(\underline{w}x)\leq |\phi_n(\underline{w}x)-\phi_n(\underline{w}y)|+\phi_n(\underline{w}y)\leq \Var_n(\phi_n)+\phi_n(\underline{w}y)\leq \overline{V} + \phi_n(\underline{w}y).
\end{align}

Combining  \eqref{67a}, \eqref{67},  when $y\in \sigma^n [\underline{w}]$ we get
\begin{align*}
    \lambda^n\mu\big([\underline{w}]\big)&\leq e^{C+\overline{V}}e^{\phi_n(\underline{w}y)}\int h(\underline{w}x)\uno_{\sigma^n[\underline{w}]}(x) ~d\nu(x) \leq e^{C+\overline{V}}e^{\phi_n(\underline{w}y)}\int h(x)d\nu(x),
\end{align*}
where $\int h(x)d\nu(x)=1$. Recalling that $\lambda=\exp(P_G(\calf))$ and that $\underline{w}y  \in [\underline{w}]$, we deduce \eqref{IneqLemma15}, concluding  the proof.
\end{proof}
{
\begin{remark}\label{rem21}Once the existence of at most one equilibrium measure is stated, we are able to show that if $\mu$ is an equilibrium measure, for every $n \geq 1$ the bound 
\begin{equation}\label{uniformbound}
\sup _{x \in \Sigma}\left|S_{n} \phi(x)-\phi_{n}(x)\right| \leq C \quad \mu \text { a.e. },
\end{equation}
arises as a direct consequence of  Lemma \ref{goodprop2} and 
the fact that the potential
$\phi=\bar{\phi}-\log\left(\frac{h}{h \circ \sigma}\right)+\log(\lambda)$ satisfies the relation 
\begin{equation}\label{goodrel2}
S_n \phi=S_n \bar{\phi}-\log\left(\frac{h}{h \circ \sigma^n}\right)+n\log(\lambda)=S_n \bar{\phi}-\bar{\phi}_n+\phi_n,    
\end{equation}
where the last identity holds directly from the definition of the normalized potential in \eqref{normalized} with $\Phi=\log(h)$.
This yields to the identity $S_n \phi-\phi_n=S_n \bar{\phi}-\bar{\phi_n}$, thus 
\begin{equation}\label{equival}
\sup_{x \in \Sigma}|S_n \phi(x)-\phi_n(x)| = \sup_{x \in \Sigma}|S_n \bar{\phi}(x)-\bar{\phi}_n(x)|\leq C  \quad \mu \text { a.e. }
\end{equation}
This partially answers the following question posed by Cuneo \cite{Cuneo2020} in Section 4.2: \textit{Is there, given any almost additive sequence $\left(\phi_n\right)_{n \geq 1}$ with the Bowen property, a function $\phi \in C(X)$ such that} 
\begin{equation}
\sup _{n \geq 1}||\phi_n-S_n \phi||_{\infty}<\infty?,
\end{equation}
Here, $||\cdot||_{\infty}$ denotes the uniform norm on $\Sigma$. In our setting, we have established that \eqref{uniformbound} holds $\mu$-almost surely, whereas in his original work Cuneo proved the existence of a limit satisfying $\phi_n = S_n \phi + u_n$ for some sequence $\{u_n\}_{n \geq 1}$ with $\lim_{n \to \infty} u_n/n = 0$. This latter condition is more restrictive, since $u_n$ is allowed to diverge to infinity sub-linearly in $n$. 
In the same article, Cuneo further showed that if $\phi$ has finite Gurevich pressure, then this pressure coincides with $P(\calf)$, and consequently they possess the same equilibrium measures. For a detailed treatment of the compact case, we refer to the more recent work of Holanda and Santana \cite{Livsictype}, where this question and other related topics are treated rigorously.
Our contribution extends these results in the sense that we not only prove the existence of equilibrium measures, but also explicitly characterize them in terms of  $\calf$. The uniform bound \eqref{uniformbound} is obtained under the  assumption that the sequence of potentials is positive recurrent. An important feature of our approach is that the limiting potential $\phi$ may be unknown, even when its existence is guaranteed. By contrast, the almost additive sequence is  explicitly given and thus provides a more natural and intrinsic description of the underlying  system.
\end{remark}
To conclude this section, we state the Bowen property for the limiting potential $\phi$.
\begin{Lema}\label{Lemma21}
Under the  assumptions of Theorem \ref{t2},  if $\mu$ is an equilibrium measure, the potential $\phi$  has the  Bowen property  for $\mu$–almost every $x \in \Sigma$.
\end{Lema}
\begin{proof}
Fix $n \geq 1$, and let $x, y \in \Sigma$ be such that $x_k = y_k$ for all $k = 0,1,\ldots,n-1$. From the triangular inequality and equation \ref{equival} we have
\[
|S_n \phi(x) - S_n \phi(y)|
\leq |S_n {\phi}(x)  - {\phi}_n(x)| 
  + |S_n {\phi}(y)  - {\phi}_n(y)| 
  + |\phi_n(x) - \phi_n(y)|
\leq 2C + \Var_n(\phi_n)\leq 2C+\bar{V}.
\]
This implies that $\Var_n(S_n \phi)\leq 2C+\Var_n(\phi_n)$ for every $n \geq 1$, so that 
  $\sup_{n \geq 1}\Var_{n}(S_n \phi)\leq 2C+\bar{V}<\infty$ for $\mu$–almost every $x \in \Sigma$, and the proof is finished. 
\end{proof}
}
\section{Uniqueness of equilibrium measures: approximation by compact sub-shits}\label{uniqueness}

 It is a well-known fact that an equilibrium measure is a Gibbs measure
if and only if $\Sigma$ is a topologically mixing with the BIP property \cite{Iommi2014}. This is a relevant point, since the techniques to prove uniqueness rely on estimates that are valid only in the BIP case. For a transitive countable Markov shift, this issue can be solved with the construction of a tight sequence of equilibrium measures $\left(\mu_{\mathcal{F}_k}\right)_{k \geq 1}$, associated to an increasing  sequence of compact Markov shifts  $\left(\Sigma_k\right)_{k \geq 1}$ converging to $\Sigma$, which are obtained explicitly.
The main result of this section is Theorem \ref{vta}, where the existence of a unique equilibrium measure is guaranteed, being a consequence of the joint use of  Theorem \ref{obs9} of the previous section, which establishes the existence of at most one equilibrium measure, which is ergodic and almost RPF and Proposition \ref{Existence} below, where we ensure the existence of at least one equilibrium measure.

\begin{teo}\label{vta}
  Let $\Sigma$ be a topologically transitive countable Markov shift and let ${\calf}$  be a Bowen almost additive positive recurrent sequence on $\Sigma$ with $P_G(\calf)<\infty$, satisfying $\lim_{k \to \infty}\sup_{n \geq 1}\Var_{n+k}(\phi_n)=0$ and
  \begin{equation}\label{eq14a}
	 \sum_{a \in S} (-\sup \phi_1|_{[a]})\exp(\sup \phi_1|_{[a]}) < \infty.
\end{equation}
 Then, there exists a unique equilibrium measure associated to  $\calf$. 
\end{teo}
\subsection*{Proof of Theorem \ref{vta}}
First of all, let us remark that the previous condition \eqref{eq14a} is more restrictive than summable, but required to guarantee the finiteness of the entropy.  {As we mentioned in Remark \ref{mixingenough}, we only need to verify the existence of an equilibrium measure for a topologically mixing Markov shift.}

We can construct a sequence $(\Sigma_k)_{k\geq 1}$ of compact Markov shifts such that $\Sigma_k\subseteq \Sigma_{k+1}$  and $\bigcup_{k=1}^\infty\Sigma_k=\Sigma$. This is always possible, since if we consider a sequence of finite alphabets $(\bar S_k)_{k\geq 1}$  such that $\bar S_k\subset \bar S_{k+1}$ and $\bigcup_{k=1}^\infty\bar S_k=S$, we can choose the alphabet $S_k$ associated to $\Sigma_k$ as 
$
S_k:=\bar S_k\cup \{c\in w_{ab}\mid a,b\in \bar S_k\},
$
where $w_{ab}$ is a word that connects  $a$ and $b$ (the existence is guaranteed since $\Sigma$ is topologically transitive). Let  $\calf_k:=(\phi_{n,k})_{n \geq 1}$ be the almost additive sequence where $\phi_{n,k}$ is $\phi_n$ restricted to $\Sigma_k$. We claim that 
\begin{align}\label{80}
    P_G(\calf)=\lim_{k\to\infty} P_G(\calf_k).
\end{align}

{

Indeed, since $\Sigma_k\subset\Sigma_{k+1}\subset\Sigma$ for every $k \geq 1$,  the sequence $\bigl(P_G(\mathcal F_k)\bigr)_{k\ge1}$ is non-decreasing and bounded from above by
$P_G(\mathcal F)$. Hence
\[
\lim_{k\to\infty}P_G(\mathcal F_k)
=
\sup_{k\ge1}P_G(\mathcal F_k)
\le
P_G(\mathcal F).
\]
For the converse inequality, we adapt the proof of
\cite[Theorem~2]{sarig} (see also  \cite[Lemma 2.1]{iomi}). From the almost additivity and the Bowen property,
the partition functions satisfy the estimate
\[
Z_n(\mathcal F,a)Z_m(\mathcal F,a)
\le
e^{C+2\bar{V}} Z_{n+m}(\mathcal F,a),
\qquad n,m\ge1.
\]
Iterating this inequality and restricting the  estimate to any
finite topologically transitive subshift $Y\subset\Sigma$, we obtain
\[
\frac1m\log Z_m(\mathcal F|_Y,a)
\le
P_G(\mathcal F|_Y)
+\frac{C+2\bar{V}}{m},
\]
Given $\varepsilon>0$, choose $m$ arbitrarily large such that
\[
P_G(\mathcal F)
<
\frac1m\log Z_m(\mathcal F,a)+\varepsilon,
\qquad
\frac{C+2\bar{V}}{m}<\varepsilon.
\]
Choosing a finite collection of periodic orbits whose contribution
approximates $Z_m(\mathcal F,a)$, and a finite topologically transitive
subshift $Y\subset\Sigma$ containing these orbits, we obtain
\[
P_G(\mathcal F)
<
\frac1m\log Z_m(\mathcal F|_Y,a)+2\varepsilon
\le
P_G(\mathcal F|_Y)+3\varepsilon.
\]
Since $\Sigma_k \nearrow \Sigma$ as $k \to \infty$, by the compact approximation, $Y\subset\Sigma_k$ for some $k$ large enough. The monotonicity of the pressure gives
\[
P_G(\mathcal F)<P_G(\mathcal F|_Y)+3\varepsilon \leq
P_G(\mathcal F_k)+3\varepsilon
\le
\sup_{k\geq 1}P_G(\mathcal F_k)+3\varepsilon.
\]
By letting $\varepsilon\to0$ we obtain ~\eqref{80}.
}
On the other hand,  Theorem 4.1  of  \cite{iomi} (see also  the references \cite{ba,ana}) ensures the existence of  a unique equilibrium measure associated to the sequence $\calf_k$ defined on $\Sigma_k$, $k \geq 1$. Moreover,  from Proposition \ref{700} we know that  
\begin{align}\label{71}
            \frac{\mu_{\calf_k}([x_0...x_{n-1}])}{\exp(\phi_{n,k}(x)-nP_G(\calf_k))}\leq \exp(C+\overline{V}).
    \end{align}
The remainder of the proof is organized in the two following results. Proposition \ref{tensa}  establishes tightness of the sequence of equilibrium measures associated to  $\{\calf_k\}_{k \geq 1}$ and consequently, from Prokhorov Theorem, the existence of  at least one accumulation point in the weak$^\star$ topology, In the meantime, Proposition \ref{Existence} guarantees the existence of at least one equilibrium measure.
 \begin{prop} \label{tensa}
     Let $\Sigma$ be a topologically transitive countable Markov shift and let ${\calf}$  be a Bowen almost additive sequence on $\Sigma$ such that $\phi_1$ is summable  and $P_G(\calf)<\infty$. Then, the sequence  $(\mu_{\mathcal{F}_k})_{k\geq 0}$ is tight.
   \end{prop}
\begin{proof}
 We only need to verify the tightness of  $(\mu_{\mathcal{F}_k})_{k\geq k_0}$ for some $k_0 \geq 1$. The proof is inspired in the previous work of  Jenkinson, Mauldin, \& Urbański  \cite{jen}, adapted to almost additive sequences. Let  $(n_m)_{m\geq 1}$  be a sub-sequence and let 
$
	K=\bigcap_{m \geq 0}\left\{x\in\Sigma: 1\leq x_m \leq n_m \right\}
$
be a compact set in the product topology. Then,

\begin{eqnarray*}
	\mu_{\mathcal{F}_k}(K^c) & = &  \mu_{\mathcal{F}_k}\left(\bigcup_{m\geq 1}\{x\in\Sigma: x_m>n_m \}\right) 
	 \leq   \sum_{m \geq 0} \sum_{a>n_m} \mu_{\mathcal{F}_k}(\{x\in\Sigma: x_m=a \}).
 \end{eqnarray*}
Since  $\mu_{\mathcal{F}_k}$ is $\sigma$-invariant, we have
 \begin{eqnarray}\label{68}
	\mu_{\mathcal{F}_k}(K^c) & \leq &  \sum_{m \geq 0} \sum_{a>n_m} \mu_{\mathcal{F}_k}([a]).
\end{eqnarray}
It suffices to show that for  $\varepsilon>0$ fixed, we can choose  $(n_m)_{m\geq 0_0}$ such that 

\begin{equation}
	\limsup_{k \to \infty}\sum_{a>n_m} \mu_{\mathcal{F}_k}([a])<\frac{\varepsilon}{2^{m+1}}.
\end{equation}
 In fact, from inequality (\ref{71}), for $a\in S_k$ and  $x\in[a]$ we have 
\begin{align*}
            \mu_{\calf_k}([a])\leq \exp(\Hat{C}+\phi_{1}(x)-P_G(\calf_k))\leq \exp((\Hat{C}+\sup \phi_1|_{[a]}-P_G(\calf_k))),
    \end{align*}
where $\hat{C}=C+\overline{V}$. Since $P_G(\calf_1)\leq P_G(\calf_{k}) \leq P_G(\calf)<\infty$,  for $k \geq 1$ it follows
\begin{align}\label{t[i]}
  \mu_{\mathcal{F}_k}([a]) &  \leq  \exp(\Hat{C}+\sup \phi_1|_{[a]}-P_G(\calf_1)).
\end{align}

Recalling that $\phi_1$ is summable, we can choose the sequence  $(n_m)_{m\geq 1}$ satisfying
\begin{equation}\label{eq14}
	 \sum_{a>n_m} \exp(\sup \phi_1|_{[a]}) < \frac{\varepsilon}{2^{m+1}}\exp(P_G(\calf_1)-\Hat{C}).
\end{equation}
Let $k_0>0$ the smallest integer such that $a\in S_{k_0}$. From  (\ref{eq14}) the next inequality holds for  $k\geq k_0$
\begin{equation*}
	 \sum_{a>n_m} \mu_{\mathcal{F}_k}([a])\leq \sum_{a>n_m} \exp(\Hat{C}+\sup \phi_1|_{[a]}-P_G(\calf_1))<\frac{\varepsilon}{2^{m+1}}.
\end{equation*}
Replacing the above identity in  \eqref{68}, we get
$\sup_{k \geq k_0}	 \mu_{\mathcal{F}_k}(K^c)<  \sum_{m \geq 0} \frac{\varepsilon}{2^{m+1}}=\varepsilon
$, concluding the proof.
\end{proof}

\begin{prop}\label{Existence}
Under the Assumptions of Proposition  \ref{tensa}, there exists at least one equilibrium measure for the positive recurrent sequence $\mathcal{F}$ on $\Sigma$.
\end{prop}
\begin{proof}
Proposition \ref{tensa} guarantees the existence of at least one accumulation point, denoted as $\mu_{\calf}$, which is expected to be an equilibrium measure. In order to prove this, we need to find a subsequence, say $(\calf_{n_\ell})_{\ell \geq 1}$, such that the next limits are satisfied simultaneously
\begin{eqnarray}
P_G(\mathcal{F})&=&\lim _{\ell \rightarrow \infty} P_G\left(\mathcal{F}_{k_\ell}\right), \label{1} \\
\limsup_{\ell\to\infty} \left(\lim_{n\to\infty}\frac{1}{n}\int \phi_{n,k_\ell}~d\mu_{\calf_{k_\ell}}\right)&=&\lim_{n\to\infty}\frac{1}{n}\int \phi_{n}~d \mu_{\calf} >-\infty,\label{3}\\
\limsup_{\ell \rightarrow \infty} h(\mu_{ \mathcal{F}_{k_\ell}}) &\leq& h\left(\mu_{ \mathcal{F}}\right). \label{2} 
\end{eqnarray}
From the variational principle \eqref{pv}, for every $\ell \geq 1$ it follows
\begin{align*}
P_G(\calf_{k_\ell})= h(\mu_{\calf_{k_\ell}}) +  \left(\lim_{n\to\infty}\frac{1}{n}\int \phi_{n,k_\ell}~d \mu_{\calf_{k_\ell}}\right),
\end{align*}   
and letting  $\ell\to\infty$ we deduce
\begin{align}\label{4}
\limsup_{\ell\to\infty}P_G(\calf_{k_\ell})\leq \limsup_{\ell\to\infty} h(\mu_{\calf_{k_\ell}}) + \limsup_{\ell\to\infty} \left(\lim_{n\to\infty}\frac{1}{n}\int \phi_{n,k_\ell}~d \mu_{\calf_{k_\ell}}\right).
\end{align}
Replacing (\ref{1}), (\ref{3}) and (\ref{2}) respectively in (\ref{4}), we obtain
    $$
P_G(\calf)\leq h(\mu_{\calf})+\lim_{n\to\infty}\frac{1}{n}\int \phi_{n}d \mu_{\calf}\leq P_G(\calf),
    $$
and henceforth, $\mu_{\calf}$ is an equilibrium measure for $\calf$. The rest of this section is devoted to the proof of \eqref{1}-\eqref{2}.

\subsection*{Proof of  \ref{1}} Follows directly from \eqref{80}. \hfill $\triangle$
\subsection*{Proof of \ref{3}}    Since $\mu_{\calf_{k_m}}$ is $\sigma$-invariant,  from Proposition \ref{t3}, for  $m\geq 1$ we have 
    $$
    \int \phi_1~d\mu_{\calf_{k_m}}-C\leq \lim_{n\to\infty}\frac{1}{n}\int \phi_n~d\mu_{\calf_{k_m}} \leq \int \phi_1~d\mu_{\calf_{k_m}}+C.
    $$
Hence, it suffices to show that $\left|\int \phi_1~d\mu_{\calf_{k_m}}\right|<\infty$ for every $m\geq 1$. Given $r>0$ fixed, set
$
\phi_1^{(r,1)}(x):= \phi_1(x)\mathbbm{1}_{[\phi_1(x)\geq -r]}
$,
that satisfies $|\phi_1^{(r)}|\leq \max \{r,\sup \phi_1 \}<\infty$, so $\left|\int \phi_1^{(r,1)}~d\mu_{\calf_{k_m}}\right|<\infty$. 
On the other hand, defining $\phi_1^{(r,2)}(x):=\phi_1\mathbbm{1}_{[\phi_1<-r]} \leq 0$, we get

\begin{eqnarray}\label{77}
\quad\quad \left|\int \phi_1^{(r,2)}~d\mu_{\calf_{k_m}}\right|=\int -\phi_1^{(r,2)}~d\mu_{\calf_{k_m}} =\sum_{a \in S}\int -\phi_1^{(r,2)}|_{[a]}~d\mu_{\calf_{k_m}} \leq \sum_{a \in S}\sup(-\phi_1|_{[a]})\mu_{\calf_{k_m}}([a]).
    \end{eqnarray}
From  condition \eqref{eq14a} and equation  \eqref{t[i]} it follows that
\begin{eqnarray*}
   \sum_{a \in S}\sup( -\phi_1|_{[a]})\mu_{\calf_{k_m}}([a]) \leq  e^{C_1}\sum_{a \in S}\sup( -\phi_1|_{[a]})\exp(\sup(\phi_1|_{[a]}))<\infty,
\end{eqnarray*}
where  $C_1=\Hat{C}-P_G(\calf_1)$ is a constant. Thus
$$
\left|\int \phi_1~d\mu_{\calf_{k_m}}\right|\leq \left|\int \phi_1^{(r,2)}~d\mu_{\calf_{k_m}}\right|+\left|\int \phi_1^{(r,1)}~d\mu_{\calf_{k_m}}\right|<\infty,
$$
concluding the proof. \hfill $\triangle$

\subsection*{Proof of \ref{2}}
Let us denote as $H(\mu \mid \calp):=H_\mu(\calp)$ the entropy of the generating partition $\calp=\{[a] \mid a \in \mathbb{N}\}$, so 
$
h(\mu)=\lim _{n \rightarrow \infty} \frac{1}{n} H\left(\mu \mid \calp^n\right)=\inf _{n \geq 1} \frac{1}{n} H\left(\mu \mid \calp^n\right)
$
 for every $\mu \in \mathcal{M}_\sigma^1(\Sigma)$. This implies that for  $\varepsilon>0$ fixed and  $n$ large enough, the next inequality holds
    \begin{equation}\label{as2}
       h(\mu_{\calf})\leq  \frac{1}{n}H(\mu_{\calf}\mid\calp^n)\leq h(\mu_{\calf})+\varepsilon.
    \end{equation}
Let us suppose that the next limit holds  
    \begin{equation}\label{pendingH}
\lim_{\ell\to\infty}\frac{1}{n_0}H(\mu_{\calf_{k_\ell}}\mid\calp^{n_0})=\frac{1}{n_0}H(\mu_{\calf}\mid\calp^{n_0})
    \end{equation}
for some $n_0\geq n$ (this will be proved later).  This implies that for some  $\ell_0\geq 1$ the next inequality applies  
    \begin{equation}\label{as3}
\frac{1}{n_0}H(\mu_{\calf_{k_j}}\mid\calp^{n_0})\leq \frac{1}{n_0}H(\mu_{\calf}\mid\calp^{n_0})+\varepsilon, \quad j \geq \ell_0.
    \end{equation}
Replacing (\ref{as2}) in 
   (\ref{as3}) we get
\begin{equation}\label{90}
   \frac{1}{n_0}H(\mu_{\calf_{k_j}}\mid\calp^{n_0}) \leq h(\mu_{\calf})+2\varepsilon,
\end{equation}
thus 
\begin{equation}\label{91}
h(\mu_{\calf_{k_j}})\leq\frac{1}{n_0}H(\mu_{\calf_{k_j}}\mid\calp^{n_0}).
\end{equation}
By taking the $\limsup$ as $j\to\infty$ in  (\ref{91}) and  (\ref{90}) respectively, we deduce
    $$
\limsup_{\ell\to\infty}h(\mu_{\calf_{k_\ell}})\leq h(\mu_{\calf})+2\varepsilon.
    $$
Since $\varepsilon>0$ is arbitrary, \eqref{2} is obtained by letting $\varepsilon\to 0^+$.  It left to prove \ref{pendingH}: 
\renewcommand{\a}{\calp}
   for $N$ large enough, there exists  $n_0\geq N$ such that $\displaystyle{(H(\mu_{\calf_{k_{\hat{m}}}}\mid\a^{n_0}))_{\hat{m}\geq 1}}$ is bounded, since $h(\mu_{\calf_{k_{\hat{m}}}})<\infty$ for every $k_{\hat{m}}$, $\hat{m} \geq 1$. Hence, there exists a sub-sequence $(k_\ell)_{\ell\geq 1}\subseteq(k_{\hat{m}})_{\hat{m}\geq 1}$ such that
$\lim_{\ell\to\infty}H(\mu_{\calf_{k_\ell}}\mid\a^{n_0})$ is bounded and finite. Also, note that for $j\geq {\hat{m}}$ and  $[\underline{w}]\in\a^{n_0}$ it follows
    $$
\inf_{\ell\geq {\hat{m}}}(-\mu_{\calf_{k_\ell}}([\underline{w}])\log(\mu_{\calf_{k_\ell}}([\underline{w}])))\leq -\mu_{\calf_{k_j}}[\underline{w}]\log(\mu_{\calf_{k_j}}([\underline{w}])).
    $$
Hence
\begin{eqnarray*}
\sum_{[\underline{w}]\in\a^{n_0}}\inf_{\ell\geq {\hat{m}}}(-\mu_{\calf_{k_\ell}}([\underline{w}])\log(\mu_{\calf_{k_\ell}}([\underline{w}])))\leq \inf_{j\geq {\hat{m}}}\sum_{[\underline{w}]\in\a^{n_0}}-\mu_{\calf_{k_j}}([\underline{w}])\log(\mu_{\calf_{k_j}}([\underline{w}])).
\end{eqnarray*}

As a direct consequence of the Fatou lemma, we have
    \begin{eqnarray}\label{87}
        \sum_{[\underline{w}]\in\a^{n_0}}\liminf_{\ell\to\infty}(-\mu_{\calf_{k_\ell}}([\underline{w}])\log(\mu_{\calf_{k_\ell}}([\underline{w}])))\leq \liminf_{\ell\to\infty}\sum_{[\underline{w}]\in\a^{n_0}}-\mu_{\calf_{k_\ell}}([\underline{w}])\log(\mu_{\calf_{k_\ell}}([\underline{w}])).
    \end{eqnarray}
Since ${\mu_{\calf}=\lim_{\ell\to\infty}\mu_{\calf_{k_\ell}}}$ in the weak-$^*$ topology, for  $[\underline{w}]\in\a^{n_0}$ we have
  \begin{align}\label{88}
      \mu_{\calf}([\underline{w}])\log(\mu([\underline{w}]))=\lim_{\ell\to\infty}\mu_{\calf_{k_\ell}}([\underline{w}])\log(\mu_{\calf_{k_\ell}}([\underline{w}])).
  \end{align}
Recalling that
  \begin{align}\label{89}
 \sum_{[\underline{w}]\in\a^{n_0}}-\mu_{\calf}([\underline{w}])\log(\mu_{\calf}([\underline{w}]))=H(\mu_{\calf}\mid\a^{n_0}),
  \end{align}
from equations (\ref{88}), (\ref{89}) in the left hand of (\ref{87}) we verify
 \begin{align*}
     H(\mu_{\calf}\mid\a^{n_0}) &\leq \liminf_{\ell\to\infty}\sum_{[\underline{w}]\in\a^{n_0}}-\mu_{\calf_{k_\ell}}([\underline{w}])\log(\mu_{\calf_{k_\ell}}([\underline{w}])).
 \end{align*}
The same steps can be used to to prove
            $$
           H(\mu_{\calf}\mid\a^{n_0}) \geq \limsup_{\ell\to\infty}\sum_{[\underline{w}]\in\a^{n_0}}-\mu_{\calf_{k_\ell}}([\underline{w}])\log(\mu_{\calf_{k_\ell}}([\underline{w}])),
    $$
so $ H(\mu_{\calf}\mid\a^{n_0})=\lim_{\ell\to\infty}H(\mu_{\calf_{k_\ell}}\mid\a^{n_0})$ and this finishes the proof of \ref{2}. \hfill $\triangle$\\
\end{proof}
{
\section{A Class of Positively Recurrent Almost Additive Families on $\mathcal{R}$}\label{examples}

Let $\Sigma$ be an arbitrary topologically transitive countable Markov shift. Let
\(d\geq 2\) and \(1>\lambda_1>\lambda_2>\cdots>\lambda_d>0\). For each
\(n\in\mathbb N\), define the diagonal matrix
\[
M_n=\operatorname{diag}\left(\lambda_1^n,\lambda_2^n,\ldots,\lambda_d^n\right),
\]
and the sequence of functions $\calg:=\{\phi_n\}_{n\geq1}$ on $\Sigma$ by
\[
\phi_n(x)
=
\log \left\|M_{x_0}M_{x_1}\cdots M_{x_{n-1}}\right\|,
\]
where \(\|\cdot\|\) denotes the matrix norm
\(
\|M\|=\mathbf{1}^{t}M\mathbf{1}\), with \(
\mathbf{1}=(1,\ldots,1)^t
\).
\begin{Lema}
The sequence of functions $\calg$ defined on $\Sigma$ satisfies the following properties:
\begin{itemize}
\item[(a)] $\calg$ is almost additive with almost-additive constant $C=\log d$;
\item[(b)] $\calg$ satisfies the Bowen property;
\item[(c)] $\calg$ satisfies $\lim_{k \to \infty}\sup_{n \geq 1}{\Var}_{n+k}(\phi_n)=0$;
\item[(d)] $\calg$ satisfies \eqref{eq14a}.
\end{itemize}
\end{Lema}
\begin{proof}
Fix $x\in\Sigma$ and $n,m\geq 1$. Set
$q_n=x_0+\cdots+x_{n-1}$ and
$q'_m=x_n+\cdots+x_{n+m-1}$. Then
$q_{n+m}=q_n+q'_m$ and
\[
e^{\phi_n(x)}=\sum_{i=1}^d\lambda_i^{q_n},\quad
e^{\phi_m \circ \sigma^n (x)}=\sum_{i=1}^d\lambda_i^{q'_m},\quad
e^{\phi_{n+m}(x)}=\sum_{i=1}^d\lambda_i^{q_n+q'_m}.
\]
Setting $a_i=\lambda_i^{q_n}$ and $b_i=\lambda_i^{q'_m}$, the sequences
$(a_i)_{i \geq 1}$ and $(b_i)_{i \geq 1}$ are decreasing. By Chebyshev's inequality,
\[
\left(\sum_{i=1}^d a_i\right)\left(\sum_{i=1}^d b_i\right)
\leq d\sum_{i=1}^d a_i b_i,
\]
whereas the reverse inequality
$(\sum_{i=1}^{d} a_i)(\sum_{i=1}^{d} b_i)=\sum_{i=1}^{d}a_ib_i+\sum_{i \neq j}a_ib_j>\sum_{i=1}^{d}a_i b_i$ is immediate. Hence,
\[
\frac1d\leq
\frac{e^{\phi_{n+m}(x)}}{e^{\phi_n(x)}e^{\phi_m \circ \sigma^n (x)}}
\leq 1.
\]
Consequently,
\[
\left|\phi_{n+m}(x)-\phi_n(x)-\phi_m \circ \sigma^n (x)\right|
\leq \log d,
\]
for every $n,m\geq 1$ and every $x\in\Sigma$. Therefore, $\mathcal G$ is almost additive with  $C=\log d$. Since $\phi_n$ depends only on the first $n$ coordinates, $\mathcal G$ satisfies $(b)$ and $(c)$. It remains to verify the condition \eqref{eq14a}. Indeed,
\begin{equation}\label{defphi1}
\phi_1(x)=\log\!\left(\lambda_1^{x_0}+\lambda_2^{x_0}+\cdots+\lambda_d^{x_0}\right),
\end{equation}
and therefore
\[
\sup_{[a]}\phi_1
=
\log\!\left(\lambda_1^a+\lambda_2^a+\cdots+\lambda_d^a\right)\geq a\log(\lambda_1).
\]
Hence,
\[
\begin{aligned}
\sum_{a=1}^{\infty}
-\sup_{[a]}\phi_1\,
e^{\sup_{[a]}\phi_1}
\le
-\log\lambda_1
\sum_{a=1}^{\infty}
a\left(\lambda_1^a+\cdots+\lambda_d^a\right) <
-d\log\lambda_1\,
\frac{\lambda_1}{(1-\lambda_1)^2}
<\infty,
\end{aligned}
\]
which completes the proof.
\end{proof}
Note that the sequence $\mathcal G$ is not additive in general. Indeed,
assume that $d=2$ and let $i\to j$ be an admissible transition. For
$x\in\Sigma$ with $x_0=i$ and $x_1=j$, we have
\[
\phi_2(x)=\log\bigl(\lambda_1^{i+j}+\lambda_2^{i+j}\bigr),
\]
whereas
\[
\begin{aligned}
\phi_1(x)+\phi_1 \circ \sigma (x)
&=\log\bigl((\lambda_1^i+\lambda_2^i)
             (\lambda_1^j+\lambda_2^j)\bigr)\\
&>\log\bigl(\lambda_1^{i+j}+\lambda_2^{i+j}\bigr)
=\phi_2(x).
\end{aligned}
\]
Thus, $\mathcal G$ is not additive.

Define the potential $g(x)=x_0\log(\lambda_1)$ on $\Sigma$. Since
$S_ng(x)=\log(\lambda_1)q_n$, it follows immediately that
\begin{equation}\label{Ineqpotentials}
0\leq \phi_n(x)-S_ng(x)\leq \log(d).
\end{equation}
Consequently, the partition functions associated with $g$ and $\calg$ satisfy
\begin{equation}\label{particiones-g}
Z_n(g,a)\leq Z_n(\calg,a)\leq d\,Z_n(g,a)
\qquad\textnormal{and}\qquad
Z_n^*(g,a)\leq Z_n^*(\calg,a)\leq d\,Z_n^*(g,a),
\end{equation}
thus 
\begin{equation}\label{presiones G}
P_G(g)=P_G(\calg).
\end{equation}
From equations \eqref{particiones-g} and \eqref{presiones G} it follows that
the potential $g$ and the almost additive sequence $\mathcal G$
have the same recurrence type. Note also that Equation \eqref{Ineqpotentials} implies
\begin{equation}\label{phin-g}
\int \lim_{n \to \infty} \frac{\phi_n}{n} d \mu=  \int g d \mu
\end{equation}
for every $\mu\in\mathcal{M}_\sigma^1(\Sigma)$ such that $\phi_1(x)$ defined in \eqref{defphi1} belongs to  $L^{1}(\mu)$.  In addition, equation \eqref{Ineqpotentials} implies that $\sup_{x \in \Sigma} |\phi_n(x)-S_ng(x)| \leq \log(d)$. To prove that the potential $g$ is Bowen, observe that  for every $x, y \in \Sigma$ we have 
$$
\lvert S_n g(x)-S_n g(y) \rvert = |\log (\lambda_1)| \left \lvert \sum_{i=0}^{n-1} (x_i-y_i)  \right \rvert \leq |\log (\lambda_1)|  \sum_{i=0}^{n-1} |x_i-y_i|,
$$
which implies  that $\Var_n (S_n g)=0$ for every $n \geq 1$.
\begin{defi}
Let $(\Sigma,\sigma)$ be a countable Markov shift over the alphabet
$\mathbb N$. We denote by $\mathcal R$ the class of topologically mixing
countable Markov shifts $(\Sigma,\sigma)$ for which there exists a
distinguished symbol $1\in\mathbb N$, called the \emph{renewal vertex},
such that for every $n\ge1$ there exists at most one admissible word
$a_0a_1\cdots a_{n-1}$ of length $n$ satisfying
$a_i=1$ if and only if $i\in\{0,n-1\}$.
\end{defi}

The class $\mathcal R$ was introduced by G.~Iommi in
\cite{iommi2007ergodic}. Countable Markov shifts belonging to
$\mathcal R$ do not satisfy the BIP property. A distinguished example of $\mathcal{R}$ is the {\it classical renewal shift} $\Sigma_{\mathrm{ren}}$ whose transition matrix $A=(A(i,j))_{i,j\in\mathbb{N}}$ satisfies
\[
A(1,i)=1,\quad \text{for every } i\geq 1,\qquad
A(i,i-1)=1,\quad \text{for every } i\geq 2,
\]
and all the remaining entries are equal to zero. 

Let $\Sigma_{\mathcal R}$ be an arbitrary countable Markov shift in the class
$\mathcal R$. Since $\Sigma_{\mathcal R}$ has at most one first-return loop
to the renewal vertex $1$ of each length, while the classical renewal shift
$\Sigma_{\mathrm{ren}}$ has exactly one such loop of every length, it follows
that
\(
P_G^{\Sigma_{\mathcal R}}(g)
\leq
P_G^{\Sigma_{\mathrm{ren}}}(g)
\), hence
\(
P_G^{\Sigma_{\mathcal R}}(g)
\leq
\log(2\lambda_1)
<\infty
\) (see  \cite{elm} for more details).

\begin{prop}\label{prop-apli1}
The almost additive sequence $\mathcal G$ defined on a countable Markov shift
$\Sigma_\mathcal{R}\in\mathcal R$ satisfies the hypotheses of Theorem~\ref{vta}.    
\end{prop}
\begin{proof}
By the previous lemma, it only remains to prove that the potential
$g$ is positively recurrent. In fact, the potential $g$ satisfies the hypotheses of Theorem~1 from \cite{freire2018equilibrium} and Theorem 1.1 from \cite{iommi2007ergodic}, respectively. Therefore, the sequence $\{tg\}_{t>0}$ is positively recurrent for every $t>0$, and in particular for $t=1$.
\end{proof}

Since the potential $g$ is positively recurrent and $P_G(g)<\infty$, the
classical Ruelle--Perron--Frobenius Theorem yields to the existence of a strictly positive
eigenfunction $h_g$, an eigenmeasure $\nu_g$, and an equilibrium measure
$\mu_g:= h_g d \nu_g$ associated to $g$. In particular,
\[
\mathcal L_g h_g=e^{P_G(g)}h_g,
\qquad
\mathcal L_g^*\nu_g=e^{P_G(g)}\nu_g.
\]
We now show that these objects also describe the almost RPF structure
associated to the almost additive sequence $\mathcal G$.

\begin{prop}\label{prop-apli2}
Let $\Sigma_{\mathcal R}\in\mathcal R$. The eigenfunction $h_g$ and
eigenmeasure $\nu_g$ associated to $g$ are, respectively, an almost
eigenfunction and an almost eigenmeasure associated to $\mathcal G$.
Moreover, the equilibrium measure $\mu_g$ associated to $g$ is the unique
equilibrium measure associated to $\mathcal G$, and hence it is
an almost-RPF measure for $\mathcal G$.
\end{prop}
\begin{proof}
Equation \eqref{Ineqpotentials}, implies
\(
e^{S_ng}\leq e^{\phi_n}\leq d\,e^{S_ng}
\).
Therefore, $\mathcal L_g^n h_g=e^{nP_G(g)}h_g$, and consequently
\[
e^{nP_G(g)}h_g
\leq
\mathcal L_{\mathcal G}^{(n)}h_g
\leq
d\,e^{nP_G(g)}h_g.
\]
Since $P_G(\mathcal G)=P_G(g)$, it follows that
\(
\mathcal L_{\mathcal G}^{(n)}h_g
=
e^{\pm \log d}e^{nP_G(\mathcal G)}h_g
\).
Thus, $h_g$ is an almost eigenfunction associated to $\mathcal G$,
with $C=\log d$. Similarly, for every non-negative $f\in L_{+}^1(\nu_g)$,
\[
\int \mathcal L_g^n f\,d\nu_g
\leq
\int \mathcal L_{\mathcal G}^{(n)}f\,d\nu_g
\leq
d\int \mathcal L_g^n f\,d\nu_g.
\]
Since $\nu_g$ is an eigenmeasure for $\mathcal L_g$ and
$P_G(\mathcal G)=P_G(g)$, we obtain
\[
e^{-\log d}e^{nP_G(\mathcal G)}\int f\,d\nu_g
\leq
\int \mathcal L_{\mathcal G}^{(n)}f\,d\nu_g
\leq
e^{\log d}e^{nP_G(\mathcal G)}\int f\,d\nu_g.
\]
Thus, $\nu_g$ is an almost eigen-measure associated to $\mathcal G$,
with $C=\log d$. Finally, since $\mu_g$ is an equilibrium measure for $g$, it satisfies
\[
P_G(g)=h(\mu_g)+\int g\,d\mu_g.
\]
From equation \eqref{phin-g} and the identity $P_G(\mathcal G)=P_G(g)$, we obtain
\[
P_G(\mathcal G)
=
h(\mu_g)
+
\lim_{n\to\infty}\frac1n\int\phi_n\,d\mu_g.
\]
Hence, $\mu_g$ is an equilibrium measure associated to $\mathcal G$.
By Proposition \ref{prop-apli1} and Theorem \ref{vta}, it is the unique equilibrium measure associated to $\mathcal G$. Furthermore, since $d\mu_g=h_g\,d\nu_g$, the measure $\mu_g$ is also
an almost-RPF measure associated to $\mathcal G$.
\end{proof}
}
\section*{Acknowledgments}
\addcontentsline{toc}{section}{Acknowledgments}
The authors thank the anonymous reviewers of this work for their careful reading, suggestions and corrections that highly improve  this paper. JLC acknowledges the partial support of  N\'ucleo Análisis Causal Empírico UCN-VRDIT 096-2022.

\bibliography{referencias}

@article{ba,
  title={Nonadditive thermodynamic formalism: equilibrium and {G}ibbs measures},
  author={Barreira, L.},
  journal={Discrete and Continuous Dynamical Systems},
  volume={16},
  number={2},
  pages={279},
  year={2006}
}

@phdthesis{elm,
  title={Medidas DLR e transições de fase tipo volume em shifts de {M}arkov com alfabeto enumerável},
  author={Beltrán, E. },
  year={2019},
  school={Universidade de São Paulo},
  type={Doctoral dissertation}
}

@article{bow,
  title={Some systems with unique equilibrium states},
  author={Bowen, Rufus},
  journal={Mathematical Systems Theory},
  volume={8},
  number={3},
  pages={193--202},
  year={1974}
}

@incollection{bowen1,
  title={Equilibrium states and the ergodic theory of Anosov diffeomorphisms},
  author={Bowen, Rufus},
  booktitle={Lecture Notes in Mathematics},
  volume={470},
  pages={11--25},
  year={1975},
  publisher={Springer}
}

@article{buzi,
  title={Uniqueness of equilibrium measures for countable {M}arkov shifts and multidimensional piecewise expanding maps},
  author={Buzzi, J{\'e}r{\^o}me and Sarig, Omri},
  journal={Ergodic Theory and Dynamical Systems},
  volume={23},
  number={5},
  pages={1383--1400},
  year={2003}
}

@phdthesis{victor2,
  title={Sobre exist{\^e}ncia de estados de equil{\'i}brio e limite em temperatura zero para shifts de {M}arkov topologicamente mixing},
  author={Vargas, V.},
  year={2015}, 
  school={Universidade de S{\~a}o Paulo},
  type={Doctoral dissertation}
}

@article{f1,
  title={A subadditive thermodynamic formalism for mixing repellers},
  author={Falconer, Kenneth J.},
  journal={Journal of Physics A: Mathematical and General},
  volume={21},
  number={14},
  pages={L737},
  year={1988}
}

@article{feke,
  title={Über die Verteilung der Wurzeln bei gewissen algebraischen Gleichungen mit ganzzahligen Koeffizienten},
  author={Fekete, M.},
  journal={Mathematische Zeitschrift},
  volume={17},
  number={1},
  pages={228--249},
  year={1923}
}

@article{iomi,
  title={Almost-additive thermodynamic formalism for countable {M}arkov shifts},
  author={Iommi, Godofredo and Yayama, Yuki},
  journal={Nonlinearity},
  volume={25},
  number={1},
  pages={165},
  year={2012}
}

@article{jen,
  title={Zero temperature limits of {G}ibbs-equilibrium states for countable alphabet subshifts of finite type},
  author={Jenkinson, Oliver and Mauldin, R. Daniel and Urbański, Mariusz},
  journal={Journal of Statistical Physics},
  volume={119},
  pages={765--776},
  year={2005}
}

@inproceedings{kolmo,
  title={A new metric invariant of transient dynamical systems and authomorphisms in {L}ebesgue spaces},
  author={Kolmogorov, Andrei Nikolaevich},
  booktitle={Dokl. Akad. Nauk SSSR (NS)},
  volume={119},
  pages={861},
  year={1958}
}

@article{m1,
  title={Dimensions and measures in infinite iterated function systems},
  author={Mauldin, R. Daniel and Urbański, Mariusz},
  journal={Proceedings of the London Mathematical Society},
  volume={3},
  number={1},
  pages={105--154},
  year={1996}
}

@article{m2,
  title={{G}ibbs states on the symbolic space over an infinite alphabet},
  author={Mauldin, R. Daniel and Urbański, Mariusz},
  journal={Israel Journal of Mathematics},
  volume={125},
  pages={93--130},
  year={2001}
}

@article{ana,
  title={The thermodynamic formalism for almost-additive sequences},
  author={Mummert, A.},
  journal = {Discrete and Continuous Dynamical Systems},
  year={2006},
}

@article{neu,
  title={Zur Operatorenmethode in der klassischen Mechanik},
  author={Neumann, Johann von},
  journal={Annals of Mathematics},
  volume={33},
  number={3},
  pages={587--642},
  year={1932}
}

@book{ruelle1,
  title={Thermodynamic formalism},
  author={Ruelle, David},
  year={1978},
  publisher={Encyclopedia of Mathematics and its Applications},
  volume={5}
}

@article{s2,
  title={Phase transitions for countable {M}arkov shifts},
  author={Sarig, Omri M.},
  journal={Communications in Mathematical Physics},
  volume={217},
  pages={555--577},
  year={2001}
}

@article{s3,
  title={Existence of {G}ibbs measures for countable {M}arkov shifts},
  author={Sarig, Omri},
  journal={Proceedings of the American Mathematical Society},
  volume={131},
  number={6},
  pages={1751--1758},
  year={2003}
}

@misc{SarLect,
  title={Lecture notes on thermodynamic formalism for topological {M}arkov shifts},
  author={Sarig, Omri},
  year={2009},
  howpublished={Penn State}
}

@article{sarig,
  title={Thermodynamic formalism for countable {M}arkov shifts},
  author={Sarig, Omri M.},
  journal={Ergodic Theory and Dynamical Systems},
  volume={19},
  number={6},
  pages={1565--1593},
  year={1999}
}

@book{seneta,
  title={Non-negative matrices and {M}arkov chains},
  author={Seneta, Eugene},
  year={2006},
  publisher={Springer Science \& Business Media}
}

@article{sinai,
  title={{G}ibbs measures in ergodic theory},
  author={Sinai, Yakov Grigorevich},
  journal={Russian Mathematical Surveys},
  volume={27},
  number={4},
  pages={21},
  year={1972}
}

@article{vere1,
  title={Geometric ergodicity in denumerable {M}arkov chains},
  author={Vere-Jones, David},
  journal={The Quarterly Journal of Mathematics},
  volume={13},
  number={1},
  pages={7--28},
  year={1962}
}

@article{vere2,
  title={Ergodic properties of nonnegative matrices. I},
  author={Vere-Jones, David},
  journal={Pacific Journal of Mathematics},
  volume={22},
  number={2},
  pages={361--386},
  year={1967}
}

@article{wal,
  title={Regularity conditions and {B}ernoulli properties of equilibrium states and measures},
  author={Walters, Peter},
  journal={Journal of the London Mathematical Society},
  volume={71},
  number={2},
  pages={379--396},
  year={2005}
}

@Book{BLL13,
	Author = {A. {Baraviera} and R. {Leplaideur} and A. O. {Lopes}},
	Title = {Ergodic optimization, zero temperature limits and the max-plus algebra. Paper from the 29th Brazilian mathematics colloquium -- 29\(^{\text o}\) Col\'oquio Brasileiro de Matem\'atica, Rio de Janeiro, Brazil, July 22 -- August 2, 2013},
	FJournal = {{Publica\c{c}\~oes Matem\'aticas do IMPA}},
	Journal = {{Publ. Mat. IMPA}},
	ISBN = {978-85-244-0356-9},
	Pages = {108},
	Year = {2013},
	Publisher = {Rio de Janeiro: Instituto Nacional de Matem\'atica Pura e Aplicada (IMPA)},
	Language = {English},
	MSC2010 = {37A60 82C70 37D35},
	Zbl = {1385.37011}
}

@article{BF,
	Author = {R. {Bissacot} and R. {Freire}},
	Title = {{On the existence of maximizing measures for irreducible countable {M}arkov shifts: a dynamical proof}},
	FJournal = {{Ergodic Theory and Dynamical Systems}},
	Journal = {{Ergodic Theory Dyn. Syst.}},
	ISSN = {0143-3857},
	Volume = {34},
	Number = {4},
	Pages = {1103--1115},
	Year = {2014},
	Publisher = {Cambridge University Press, Cambridge},
	Language = {English},
	DOI = {10.1017/etds.2012.194},
	MSC2010 = {37J50 54H20 37B10},
	Zbl = {1310.37026}
}

@Article{Gu,
	Author = {B. M. {Gurevich}},
	Title = {{A variational characterization of one-dimensional countable state {G}ibbs random fields}},
	FJournal = {{Zeitschrift f\"ur Wahrscheinlichkeitstheorie und Verwandte Gebiete}},
	Journal = {{Z. Wahrscheinlichkeitstheor. Verw. Geb.}},
	ISSN = {0044-3719},
	Volume = {68},
	Pages = {205--242},
	Year = {1984},
	Publisher = {Springer, Berlin},
	Language = {English},
	DOI = {10.1007/BF00531778},
	MSC2010 = {60K35 60G60 60J10},
	Zbl = {0556.60042}
}

@article{Ru,
	Author = {D. {Ruelle}},
	Title = {{Statistical mechanics of a one-dimensional lattice gas}},
	FJournal = {{Communications in Mathematical Physics}},
	Journal = {{Commun. Math. Phys.}},
	ISSN = {0010-3616},
	Volume = {9},
	Pages = {267--278},
	Year = {1968},
	Publisher = {Springer, Berlin/Heidelberg},
	Language = {English},
	DOI = {10.1007/BF01654281},
	Zbl = {0165.29102}
}

@article{Cuneo2020,
	author = {Cuneo, No{\'e}},
	date = {2020/08/01},
	doi = {10.1007/s00220-020-03780-7},
	id = {Cuneo2020},
	isbn = {1432-0916},
	journal = {Communications in Mathematical Physics},
	number = {3},
	pages = {2579--2595},
	title = {Additive, Almost Additive and Asymptotically Additive Potential Sequences Are Equivalent},
	url = {https://doi.org/10.1007/s00220-020-03780-7},
	volume = {377},
	year = {2020}}

@misc{cao2025,
      title={Equilibrium States, Zero Temperature Limits and Entropy Continuity for Almost-Additive Potentials}, 
      author={Jie Cao},
      year={2025},
      eprint={2505.16729},
      archivePrefix={arXiv},
      primaryClass={math.DS},
      url={https://arxiv.org/abs/2505.16729}, 
}

@article{Iommi2014,
	author = {Iommi, Godofredo and Yayama, Yuki},
	date = {2014/04/01},
	doi = {10.1007/s10955-014-0943-9},
	id = {Iommi2014},
	isbn = {1572-9613},
	journal = {Journal of Statistical Physics},
	number = {1},
	pages = {23--46},
	title = {Zero Temperature Limits of {G}ibbs States for Almost-Additive Potentials},
	url = {https://doi.org/10.1007/s10955-014-0943-9},
	volume = {155},
	year = {2014}}

@article{bir1,
	address = {United States},
	author = {Birkhoff, George D. },
	doi = {10.1073/pnas.17.2.656},
	id = {cdi{\_}crossref{\_}primary{\_}10{\_}1073{\_}pnas{\_}17{\_}2{\_}656},
	isbn = {0027-8424},
	journal = {Proceedings of the National Academy of Sciences - PNAS},
	journal1 = {Proc Natl Acad Sci U S A},
	number = {12},
	pages = {656--660},
	publisher = {National Academy of Sciences of the United States of America},
	title = {Proof of the Ergodic Theorem},
	volume = {17},
	year = {1931}}

@article{IommiYayama2017,
  author = {Iommi, Godofredo and Yayama, Yuki},
  title = {Weak {G}ibbs measures as {G}ibbs measures for asymptotically additive sequences},
  journal = {Proceedings of the American Mathematical Society},
  volume = {145},
  year = {2017},
  pages = {1599--1614}
}

@article{BomfimVarandas2015,
  author = {Bomfim, Thiago and Varandas, Paulo},
  title = {Multifractal analysis of the irregular set for almost-additive sequences via large deviations},
  journal = {Nonlinearity},
  volume = {28},
  year = {2015},
  pages = {3563--3585}
}

@article{Yayama2016,
  author = {Yayama, Yuki},
  title = {On factors of {G}ibbs measures for almost additive potentials},
  journal = {Ergodic Theory and Dynamical Systems},
  volume = {36},
  year = {2016},
  pages = {276--309}
}

@article{iommi2007ergodic,
  title={Ergodic optimization for renewal type shifts},
  author={Iommi, Godofredo},
  journal={Monatshefte f{\"u}r Mathematik},
  volume={150},
  number={2},
  pages={91--95},
  year={2007},
  publisher={Springer}
}

@article{freire2018equilibrium,
  title={Equilibrium states and zero temperature limit on topologically transitive countable {M}arkov shifts},
  author={Freire, Ricardo and Vargas, Victor},
  journal={Transactions of the American Mathematical Society},
  volume={370},
  number={12},
  pages={8451--8465},
  year={2018}
}

@article{Livsictype,
    author = {Holanda, Carllos Eduardo and Santana, Eduardo},
    title = {A {L}ivšic-type theorem and some regularity properties for nonadditive sequences of potentials},
    journal = {Journal of Mathematical Physics},
    volume = {65},
    number = {8},
    pages = {082703},
    year = {2024},
    month = {08},
    issn = {0022-2488},
    doi = {10.1063/5.0181706},
    url = {https://doi.org/10.1063/5.0181706},
    eprint = {https://pubs.aip.org/aip/jmp/article-pdf/doi/10.1063/5.0181706/20127299/082703_1_5.0181706.pdf},
}
\bibliographystyle{acm}

\end{document}